\documentclass[11pt]{article}
\usepackage[a4paper,margin=25mm]{geometry}
\usepackage{amsmath,amssymb,amsthm,mathtools,bm}
\usepackage{graphicx,booktabs,array,float}
\usepackage[colorlinks=true,linkcolor=blue,citecolor=blue,urlcolor=blue]{hyperref}
\usepackage{xcolor}

\definecolor{revisionblue}{RGB}{0,90,170}
\newcommand{\modify}[1]{{\color{revisionblue}#1}}
\numberwithin{equation}{section}
\newtheorem{theorem}{Theorem}[section]
\newtheorem{lemma}[theorem]{Lemma}
\newtheorem{proposition}[theorem]{Proposition}
\newtheorem{corollary}[theorem]{Corollary}
\theoremstyle{remark}\newtheorem{remark}[theorem]{Remark}
\newcommand{\eps}{\varepsilon}

\newcommand{\Szero}{\mathcal S_0}
\newcommand{\Per}{\operatorname{Per}}
\newcommand{\Div}{\operatorname{div}}
\newcommand{\dd}{\,dx}
\newcommand{\B}{\mathcal B}

\newcommand{\tr}{\operatorname{tr}}
\newcommand{\Wulff}{\mathcal W}

\newcommand{\wa}{\omega_a}

\newcommand{\Lbox}{\ell_{\rm box}}
\newcommand{\R}{\mathbb R}

\graphicspath{{figures/}}

\title{A diffuse-interface Landau–de Gennes model for nematic droplets: Nonconvex anchoring and tactoid tips}
\author{Sisi Guan, Yucen Han}
\date{}

\begin{document}\maketitle

\begin{abstract}
We propose a diffuse-interface Landau--de Gennes model to capture the formation of sharp tips in nematic tactoids. For a fixed full-amplitude uniaxial tensor, the models of Wu et al.\ [SIAM J. Math. Anal., 2025] and Shi et al.\ [SIAM J. Appl. Math., 2026] yield Wulff shapes with smooth axial endpoints. We adapt the anchoring law of Prinsen and van der Schoot to the level sets of the phase field and add a diffuse Willmore term. The resulting anchoring density is positively one-homogeneous in the phase gradient and nonconvex at the uniaxial reference state. For fixed interface thickness $\eps>0$ and any Willmore coefficient $\beta>0$, minimizers exist on a periodic box. As $\eps\to0$ with $\beta>0$ and $\beta=o(\eps^2)$, we prove joint $\Gamma$-convergence in the tensor and phase fields to a sharp-interface energy with an explicit anisotropic surface tension obtained by convexification at each phase level followed by integration. The small-droplet limit yields anisotropic perimeter minimization over constant tensors and localized droplets. In the full-space Wulff problem, minimizing tensors approach the full-amplitude uniaxial family as the anchoring strength $\eta\to\infty$. For sufficiently large finite $\eta$, every planar minimizing Wulff shape has two axial tips. In three dimensions, every minimizing tensor is biaxial, and the axial opening angle is asymptotic to $\sqrt{6/\eta}$ in one axial principal section and equal to $\pi$ in the other. Diffuse-interface computations in both dimensions yield pointed profiles in qualitative agreement with the optimized Wulff shapes.
\end{abstract}
\section{Introduction}\label{sec:intro}

Liquid crystals flow like liquids while retaining orientational order~\cite{andrienko2018introduction,StephenStraley1974}. In a nematic, the molecules align preferentially along a local axis, the director, whose two orientations are equivalent~\cite{Chandrasekhar1992,deGennesProst1993}. When the nematic and isotropic phases coexist, nematic droplets can form within the isotropic fluid.
Droplet shape and internal order can vary together, from a nearly spherical droplet with a radial texture to an elongated spindle with a director aligned along its long axis~\cite{shi2026analyzing,jamali2015experimental}.

One widely studied form of nematic droplets is the spindle-shaped tactoid, which can have a sharp tip at each end of its long axis. Tactoids exist across a wide range of physical and biological systems \cite{kim2013morphogenesis,kaznacheev2002prolate,oakes2007growth,bagnani2019amyloid}.
In a homogeneous tactoid the director remains nearly uniform along the long axis, whereas in a fully bipolar tactoid it bends to follow the interface, with a surface point defect at each pole. Intermediate configurations have curved director fields with virtual defects outside the droplet~\cite{jamali2015experimental,prinsen2004continuous}. In systems of long rigid rods, surface anchoring favors tangential alignment at the nematic--isotropic interface~\cite{prinsen2003shape,chen1992numerical}. In uniformly aligned amyloid fibril tactoids, half the opening angle at the tip has been used to estimate the dimensionless anchoring strength~\cite{bagnani2019amyloid}. Amyloid tactoids have also been used to organize gold nanorods into plasmonic assemblies~\cite{yuan2021plasmonic}.

Mathematical models of nematic droplets describe how interfacial anchoring couples droplet shape to the director field. 
In sharp-interface models of tactoids, Prinsen and van der Schoot combined Frank elasticity in the droplet with a Rapini--Papoular-type surface energy that favors tangential alignment~\cite{prinsen2003shape}. They described a continuous crossover from homogeneous toward bipolar textures as the droplet grows~\cite{prinsen2004continuous}. 
In a diffuse-interface model of droplet retraction, Yue et al. represented the interface by a phase field and coupled its gradient to the director to model anchoring~\cite{yue2005interfacial}. Ericksen models allow the degree of nematic order to vary as well. Lin and Wang derived
tangential and other anchoring conditions in the sharp-interface limit of an Ericksen model~\cite{lin2023isotropic}. Diegel and Walker coupled the Ericksen energy to a Cahn--Hilliard phase field and a weak anchoring energy to compute droplet equilibria and gradient-flow dynamics~\cite{diegel2019finite}.


Recent diffuse-interface Landau--de Gennes models for nematic droplets use a scalar phase field $\phi$ to locate the droplet and a tensor $Q$ to describe the local orientation and degree of nematic order. Wu et al.~\cite{wu2025diffuse} coupled these fields through an anchoring energy quadratic in the phase-field gradient. They recovered a radial state with a central $+1$ defect and an elongated polar state with two $+1/2$ defects along its long axis. Shi et al.~\cite{shi2026analyzing} subsequently modified the model to account for the decay of nematic order outside the droplet and observed more pronounced droplet ends in their numerical simulations. Guan et al.~\cite{guan2026simultaneous} showed how the relative widths of the phase-field and tensor transition layers affect the limiting surface tension. For a prescribed full-amplitude uniaxial tensor, however, both the surface tension of Wu et al.~\cite{wu2025diffuse} and the iterated-limit surface tension of Shi et al.~\cite{shi2026analyzing} yield Wulff shapes with smooth axial endpoints. This raises the question of whether a diffuse-interface Landau--de Gennes model can produce equilibrium tactoids with sharp tips in the sharp-interface limit.

The Wulff construction relates this question to the angular dependence of the surface tension~\cite{chandrasekhar1966surface}. For a uniform director $n$ and unit interface normal $\nu$, Prinsen and van der Schoot showed that the tension $\gamma_0[1+\omega(n\cdot\nu)^2]$ gives two axial tips when $\omega>1$, and that their opening angle decreases as $\omega$ increases~\cite{prinsen2003shape}. Inspired by this result, we replace the quadratic weight $\eps|\nabla\phi|^2$ by $|\nabla\phi|$ in our modified model. The resulting anchoring density is positively one-homogeneous and generally nonconvex in $\nabla\phi$. 

This nonconvexity poses two challenges in the analysis. First, at fixed interface thickness, the anchoring energy is generally not weakly lower semicontinuous with respect to $\nabla\phi$. We introduce a diffuse Willmore term to obtain an $H^2$ bound on $\phi$, which yields strong compactness of $\nabla\phi$ in $L^2$ and hence the existence of minimizers. Second, in the sharp-interface limit, oscillations of the phase gradient may lower the interfacial energy. Under the scaling $\beta=o(\varepsilon^2)$, we establish joint $\Gamma$-convergence in $Q$ and $\phi$ and derive an explicit expression for the limiting surface tension. This tension is obtained by convexifying the combined mixing and anchoring density in the gradient variable at each phase level and then integrating across the transition. The lower bound relies on a dual representation of the relaxed density with test fields depending smoothly on $Q$. For the upper bound, we combine one-dimensional transition profiles with localized gradient oscillations while keeping the Willmore contribution negligible.

In the small-droplet limit $\lambda\to0$, the tensor becomes spatially constant for almost minimizers of the localized problem. In the full-space Wulff problem, every planar minimizing shape has two axial tips at sufficiently strong finite anchoring. In three dimensions, the minimizing tensors are biaxial at sufficiently strong finite anchoring, even though they approach the full-amplitude uniaxial family in the strong-anchoring limit. The section through the longest and shortest axes has two axial tips, whereas the opening angle at each axial endpoint in the other axial principal section is $\pi$. We numerically compare the diffuse tactoids with the Wulff shapes obtained by optimizing the constant tensor in two and three dimensions, and further compare the optimized Wulff shapes with their full-amplitude uniaxial counterparts. Additional planar computations at fixed interface thickness show how increasing the Willmore coefficient broadens the tactoid tip.


The paper is organized as follows. Section~\ref{sec:model} introduces the diffuse-interface model, and Section~\ref{sec:existence} proves the existence of minimizers at fixed interface thickness. Section~\ref{sec:sharp} establishes the sharp-interface limit and derives the effective surface tension. Section~\ref{sec:corner} studies the subsequent small-droplet limit and characterizes the tips of the resulting Wulff shapes. In Section~\ref{sec:numerical}, we present the numerical results of diffuse tactoids and optimized Wulff shapes to validate the analytical results.

\section{Mathematical model}\label{sec:model}

\subsection{Free energy}\label{sec:dimensional-model}
We consider a nematic droplet in an isotropic medium on the periodic box $\Omega=\R^3/(\ell\mathbb Z)^3$, with $\ell>0$. The Landau--de Gennes theory~\cite{deGennesProst1993,deGennes1971short} use a tensor $Q:\Omega\to\Szero^3$ to describe the local orientation and degree of nematic order.  Here
\[
    \Szero^3=\{R\in\R^{3\times 3}:R=R^\top,\ \tr R=0\},
\]
is equipped with the Frobenius norm. The nematic free energy combines a bulk potential in $Q$ with an elastic term that penalizes spatial variations of $Q$~\cite{majumdar2010landau}.

To track the droplet interface, we introduce a scalar phase field $\phi:\Omega\to\R$ that is close to $1$ inside the nematic droplet and to $0$ in the surrounding isotropic medium. 
A Cahn--Hilliard mixing energy penalizes the diffuse transition between the two phases~\cite{cahn1958interfacial}. In the sharp-interface limit, the mixing energy alone yields a perimeter functional~\cite{modica1987gradient}. Both fields are dimensionless, and the droplet volume is prescribed by the mass constraint $\int_\Omega\phi\,dx=m$ with $0<m<|\Omega|$. Coupling these two descriptions yields the total free energy of the nematic droplet, which we formulate next.

The dimensional free energy is
\begin{equation}\label{eq:physical-energy}
    \mathcal E(Q,\phi)=\mathcal E_{\rm N}+\mathcal E_{\rm void}+\mathcal E_{\rm mix}+\mathcal E_{\rm anch}+\mathcal E_{\rm W}.
\end{equation}

\emph{(a) Nematic energy.}
We use the one-constant approximation for the elastic term and write the nematic energy as
\begin{equation}\label{eq:energy-nematic}
    \mathcal E_{\rm N}(Q,\phi)=\int_\Omega \phi^2\left(\frac K2|\nabla Q|^2+CV_3(Q)\right)\,dy,
\end{equation}
where $K>0$ is the elastic constant. The weight $\phi^2$ equals one in the pure nematic phase ($\phi=1$) and vanishes in the pure isotropic phase ($\phi=0$). The bulk potential $V_3$ is defined by
\begin{equation}\label{eq:spatialbulk}
    F_b(Q)=\frac A2\tr(Q^2)-\frac B3\tr(Q^3)+\frac C4\bigl(\tr(Q^2)\bigr)^2,\quad V_3(Q)=\frac{F_b(Q)-\min_{R\in\Szero^3}F_b(R)}{C}.
\end{equation}
We assume $B,C>0$ and work in the nematic regime $A<B^2/(27C)$. The minimizers of $V_3$ are the uniaxial tensors
\begin{equation}\label{eq:s+}
    Q=s_+\left(n\otimes n-\frac{I_3}{3}\right),\qquad n\in\mathbb S^2,\qquad s_+=\frac{B+\sqrt{B^2-24AC}}{4C}.
\end{equation}

\emph{(b) Void energy.}
Outside the nematic droplet, the void energy favors the isotropic state, i.e., $Q=0$. We define it by
\begin{equation}\label{eq:energy-void}
    \mathcal E_{\rm void}(Q,\phi)=\int_\Omega(1-\phi)^2\left(\frac{K_{\rm v}}2|\nabla Q|^2+C_{\rm v}|Q|^2\right)\,dy,
\end{equation}
where $K_{\rm v},C_{\rm v}>0$. We weight both terms in the void energy by $(1-\phi)^2$ so that the void contribution vanishes in the pure nematic phase. This modifies the phase-independent gradient term in the void penalty of Shi et al.~\cite[Eq.~(2.12)]{shi2026analyzing}. The combined elastic coefficient from \eqref{eq:energy-nematic} and \eqref{eq:energy-void} is $K$ at $\phi=1$ and $K_{\rm v}$ at $\phi=0$. It remains uniformly positive, since $K\phi^2+K_{\rm v}(1-\phi)^2\geq\tfrac12\min\{K,K_{\rm v}\}$.

\emph{(c) Mixing energy.}
The isotropic cost of forming an interface is given by the Cahn--Hilliard energy~\cite{cahn1958interfacial},
\begin{equation}\label{eq:energy-mixing}
    \mathcal E_{\rm mix}(\phi)=\gamma_p\int_\Omega\left(\frac{W(\phi)}{\xi}+\frac{\xi L}{2}|\nabla\phi|^2\right)\,dy,
\end{equation}
where $\gamma_p>0$, $L>0$ is dimensionless, and the double-well potential $W(t)=t^2(1-t)^2$ favors the two pure phases $\phi=0$ and $\phi=1$. For fixed $L$, the parameter $\xi>0$ sets the thickness scale of the diffuse interface.

\emph{(d) Anchoring energy.}
For a uniform director $n$, Prinsen and van der Schoot~\cite[Eq.~(2) and Sec.~IV]{prinsen2003shape} considered the surface tension $\gamma(\nu)=\gamma_0\bigl[1+\omega(n\cdot\nu)^2\bigr]$, where $\nu$ is the unit interface normal and $\omega$ is the dimensionless anchoring strength. The corresponding Wulff shape has two axial tips when $\omega>1$. In our dimensional notation, the anchoring terms of Wu et al.~\cite{wu2025diffuse} and Shi et al.~\cite[Eq.~(2.9)]{shi2026analyzing} use the weight $\xi|\nabla\phi|^2$. We retain the angular dependence and replace this weight by $|\nabla\phi|$. For a unit normal $\nu$, the anchoring energy per unit area is $\gamma_a|M(Q)\nu|^2$, where $M(Q)=Q+s_+I_3/3$ and $\gamma_a\geq0$ is the anchoring strength. For the equilibrium uniaxial tensor $Q=s_+(n\otimes n-I_3/3)$, this density reduces to $\gamma_a s_+^2(n\cdot\nu)^2$ and vanishes for tangential alignment, as in the Rapini--Papoular law~\cite{rapini1969distorsion}.

Write $\Sigma_t=\{y\in\Omega:\phi(y)=t\}$ and let $\nu_\phi=\nabla\phi/|\nabla\phi|$ wherever $\nabla\phi\ne0$. Integrating this anchoring energy per unit area over the level sets of $\phi$ and applying the coarea formula~\cite[Sec.~3.4]{EG} gives
\begin{equation}\label{eq:energy-anchoring}
    \mathcal E_{\rm anch}(Q,\phi)=\gamma_a\int_{\mathbb R}\int_{\Sigma_t}|M(Q)\nu_\phi|^2\,d\mathcal H^2\,dt=\gamma_a\int_\Omega b_3(Q,\nabla\phi)\,dy,
\end{equation}
where the three-dimensional anchoring density is
\begin{equation}\label{eq:modeldensities}
    b_3(Q,p)=
    \begin{cases}
        |M(Q)p|^2/|p|, & p\ne0,\\
        0, & p=0.
    \end{cases}
\end{equation}
For each $Q$, the density $b_3(Q,\cdot)$ is positively one-homogeneous. At the uniaxial reference state $Q=s_+(n\otimes n-I_3/3)$, it is nonconvex. Indeed, for any unit vector $e\perp n$,
\[
    b_3(Q,n)=s_+^2>\frac{b_3(Q,n+e)+b_3(Q,n-e)}{2}=\frac{s_+^2}{\sqrt{2}}.
\]
We relax the combined mixing and anchoring density in Section~\ref{sec:sharp}. For the full-amplitude uniaxial tensor, the resulting surface tension yields a Wulff shape with two tips at sufficiently strong anchoring, see Proposition~\ref{ri:prop:tips}.

\emph{(e) Diffuse Willmore regularization.}
Following Torabi et al.~\cite{Torabi}, we use a diffuse Willmore term to regularize the phase field in the presence of nonconvex anchoring. This term approximates the squared mean-curvature energy of a smooth interface~\cite{roger2006modified}. The first variation of \eqref{eq:energy-mixing}, scaled by $\xi/\gamma_p$, is $W'(\phi)-\xi^2L\Delta\phi$. We define
\begin{equation}\label{eq:energy-willmore}
    \mathcal E_{\rm W}(\phi)=\frac{\kappa}{2\xi^3}\int_\Omega\bigl(\xi^2L\Delta\phi-W'(\phi)\bigr)^2\,dy,
\end{equation}
where $\kappa>0$ controls the strength of the penalty. For fixed $\xi,\kappa>0$, the mixing term \eqref{eq:energy-mixing} and the Willmore term \eqref{eq:energy-willmore} together give an $H^2(\Omega)$ bound on the phase fields of any minimizing sequence. In the proof of Theorem~\ref{thm:existence}, we use the resulting strong $L^2(\Omega)$ convergence of the gradients along a subsequence to pass to the limit in the anchoring energy.

\subsection{Planar reduction}

According to the thin-film reduction of Han et al.~\cite{han2020reduced}, at a special reduced temperature $A = -\frac{B^2}{3C}$, the relation between the three-dimensional order tensor $Q_3$ and the reduced LdG or planar order parameter $Q_2\in\Szero^2$ is
\begin{equation}\label{eq:planar-embedding}
    Q_3=
    \begin{pmatrix}
        Q_2+\dfrac{s_+}{6}I_2 & 0\\[2pt]
        0 & -\dfrac{s_+}{3}
    \end{pmatrix}.
\end{equation}
where
\[\Szero^2=\{R\in\R^{2\times 2}:R=R^\top,\ \tr R=0\}.
\]

We consider fields independent of the out-of-plane coordinate $y_3$. Write $y'=(y_1,y_2)$ and let $\Omega_2=\R^2/(\ell\mathbb Z)^2$ be the planar periodic box. We take the planar energies per unit length in the $y_3$ direction. By \eqref{eq:planar-embedding}, $|\nabla_y Q_3|^2=|\nabla_{y'}Q_2|^2$, $\nabla_y\phi=(\nabla_{y'}\phi,0)$ and $\Delta_y\phi=\Delta_{y'}\phi$.

The embedding \eqref{eq:planar-embedding} maps each planar tensor $Q_2=s_+(n\otimes n-I_2/2)$, $n\in\mathbb S^1$, to a three-dimensional uniaxial equilibrium tensor with director $(n,0)$. Restricting the dimensionless bulk potential $V_3$ in \eqref{eq:spatialbulk} to this embedding and using the equilibrium relation $2Cs_+^2-Bs_++3A=0$, gives
\begin{equation}\label{eq:planarbulk}
    V_2(Q_2):=V_3(Q_3)=\frac14\left(|Q_2|^2-\frac{s_+^2}{2}\right)^2,
\end{equation}
where $s_+=B/C$. The planar nematic energy uses $Q_2$ and $V_2$ in \eqref{eq:energy-nematic}, with integration over $\Omega_2$.

Under \eqref{eq:planar-embedding}, the exterior potential $|Q_3|^2$ in \eqref{eq:energy-void} becomes $|Q_2|^2+s_+^2/6$. We subtract its minimum $s_+^2/6$ to define the planar exterior potential $|Q_2|^2$, which vanishes at the planar isotropic state $Q_2=0$.

The planar mixing energy is given by \eqref{eq:energy-mixing} with $\Omega$ and $\nabla_y$ replaced by $\Omega_2$ and $\nabla_{y'}$, respectively.

For an in-plane vector $p\in\R^2$, \eqref{eq:planar-embedding} gives $\left(Q_3+\frac{s_+}{3}I_3\right)(p,0)=\left(\left(Q_2+\frac{s_+}{2}I_2\right)p,0\right)$. We therefore define the planar anchoring density by restriction, $b_2(Q_2,p):=b_3(Q_3,(p,0))$. 
\begin{equation}\label{eq:dancho}
    b_2(Q_2,p)=
    \begin{cases}
        \dfrac{\left|\left(Q_2+\frac{s_+}{2}I_2\right)p\right|^2}{|p|},
        & p\ne 0,\\[6pt]
        0, & p=0,
    \end{cases}
    \qquad p\in\R^2.
\end{equation}

The planar Willmore energy is given by \eqref{eq:energy-willmore} with $\Omega$ and $\Delta_y$ replaced by $\Omega_2$ and $\Delta_{y'}$, respectively.

\subsection{Dimensionless energy}\label{sec:dimensionalextension}
We rescale the three-dimensional energy by setting $x=y/\ell_0$, with $\ell_0>0$, and dividing $\mathcal E$ by $\sqrt{KC}\,\ell_0^2$. For $d=2,3$, we write the dimensionless model on the periodic box $\Omega=\Omega_{\Lbox}=\R^d/(\Lbox\mathbb Z)^d$, where $\Lbox=\ell/\ell_0$. We prescribe a dimensionless phase mass $v\in(0,|\Omega|)$, obtained by dividing the dimensional phase mass by $\ell_0^d$.

The dimensionless parameters are
\begin{equation}\label{eq:nondim}
    \eps=\frac{\xi}{\ell_0},\quad\lambda=\ell_0\sqrt{\frac{C}{K}},\quad\beta= \frac{\kappa}{\sqrt{KC}\,\ell_0^2},\quad \omega_p= \frac{\gamma_p}{\sqrt{KC}},\quad\omega_a=\frac{\gamma_a}{\sqrt{KC}},\quad\omega_v=\frac{C_{\rm v}}{C}.
\end{equation}
With $L_{\rm void}=K_{\rm v}/(\omega_v K)$, the free energy in either dimension is
\begin{equation}\label{eq:fixedenergy}
    F_{\eps,\lambda,\beta;\omega_a}^{(d)}(Q,\phi)=\B_\lambda^{\rm diff}(Q,\phi)+\omega_p S_\eps(\phi)+\omega_a\int_\Omega b_d(Q,\nabla\phi)\dd+\beta D_\eps(\phi).
\end{equation}
Here $b_d$ is the anchoring density defined in \eqref{eq:dancho}. With $V_2$ and $V_3$ given by \eqref{eq:planarbulk} and \eqref{eq:spatialbulk}, respectively, the tensor energy combines the nematic and isotropic contributions,
\begin{equation}\label{eq:bulkdiffuse}
    \B_\lambda^{\rm diff}(Q,\phi)=\int_\Omega\Big(\frac{\phi^2+\omega_vL_{\rm void}(1-\phi)^2}{2\lambda}|\nabla Q|^2+\lambda\phi^2 V_d(Q)+\omega_v\lambda(1-\phi)^2|Q|^2\Big)\dd.
\end{equation}
The mixing and Willmore terms are
\begin{align}
    S_\eps(\phi)&=\int_\Omega\left(\frac{W(\phi)}{\eps}+\frac{\eps L}{2}|\nabla\phi|^2\right)\dd,\label{eq:mixing}\\
    D_\eps(\phi)&=\frac{1}{2\eps^3}\int_\Omega\bigl(\eps^2L\Delta\phi-W'(\phi)\bigr)^2\dd.\label{eq:willmore}
\end{align}

Since $\Omega$ is a flat torus, we omit the subscript $\mathrm{per}$ from the Sobolev and smooth function spaces on $\Omega$. The admissible class is
\begin{equation}\label{eq:generaladmissible}
    \mathcal A_v^{(d)}= \left\{(Q,\phi)\in H^1(\Omega;\Szero^d)\times H^2(\Omega): \int_\Omega \phi\,dx=v\right\}.
\end{equation}
For $d=2,3$, the embeddings $H^2(\Omega)\hookrightarrow L^\infty(\Omega)$ and $H^1(\Omega)\hookrightarrow L^4(\Omega)$, together with $b_d(Q,p)\leq (|Q|+s_+/d)^2|p|$, ensure that the energy is finite on $\mathcal A_v^{(d)}$. We extend it to $L^2(\Omega;\Szero^d)\times L^1(\Omega)$ by assigning the value $+\infty$ outside $\mathcal A_v^{(d)}$.

Table~\ref{tab:parameter-problems} summarizes the variational problems
and the order in which the three limits: sharp-interface limit, small-droplet limit, and strong anchoring limit are taken.
To relate the first two successive limits to dimensional physical parameters, we
fix $K,C>0$ and $p>0$, and assume
\begin{equation}\label{eq:physical-parameter-family}
\ell_0=t\sqrt{\frac KC},
\qquad
\xi=rt\sqrt{\frac KC},
\qquad
\kappa=K\sqrt{\frac KC}\,t^2r^{2+p},
\qquad r,t>0.
\end{equation}
According to \eqref{eq:nondim}, the corresponding dimensionless parameters satisfy
\begin{equation}\label{eq:physical-limit-identities}
    \eps=\frac{\xi}{\ell_0}=r,\quad \lambda=\ell_0\sqrt{\frac CK}=t,\quad \beta=\frac{\kappa}{\sqrt{KC}\,\ell_0^2}=r^{2+p},\quad \frac{\beta}{\eps^2}=\frac{\kappa}{\sqrt{KC}\,\xi^2}=r^p.
\end{equation}
Thus, taking $r\to0$ at fixed $t$ realizes the first limit, $\eps\to0$ with $\beta=o(\eps^2)$. Subsequently, taking $t\to0$ realizes $\lambda\to0$. These two limits correspond to the sharp-interface limit and small-droplet limit, which are qualitatively supported by experimental observations. The macroscopic shape relaxation of tactoids in $\beta$-lactoglobulin amyloid fibril suspensions has been successfully described in terms of interfacial tension, surface anchoring, and bulk elasticity, lending support to the sharp-interface approximation~\cite{Almohammadi2022Relaxation}. Nearly homogeneous director fields are typically observed in small tactoids at equilibrium~\cite{Almohammadi2020Flow}. According to \eqref{eq:nondim}, we have
\begin{equation*}
    \gamma_a = \omega_a\sqrt{KC}.
\end{equation*}
With large $\omega_a$, the strong tangential/planar anchoring $\gamma_a$ on the interface is supported by experiments. The shape-based estimates in \cite{kim2013morphogenesis} suggest an anchoring-to-surface-tension ratio of order ten, motivating the investigation of strong interfacial anisotropy.

\begin{table}[htbp]
\centering
\small
\setlength{\tabcolsep}{4pt}
\renewcommand{\arraystretch}{1.2}
\caption{Variational problems and parameter regimes.
The first three problems are posed on a fixed periodic box.
The dimension $d$, the phase mass $v$, and all unlisted coefficients
are fixed.}
\label{tab:parameter-problems}
\begin{tabular}{@{}
    >{\raggedright\arraybackslash}p{0.22\linewidth}
    >{\raggedright\arraybackslash}p{0.48\linewidth}
    >{\raggedright\arraybackslash}p{0.24\linewidth}
@{}}
\toprule
Result & Variational problem and variables & Parameter regime \\
\midrule

Existence of diffuse minimizers\newline
Theorem~\ref{thm:existence}
&
$\displaystyle\min_{(Q,\phi)\in\mathcal A_v^{(d)}}F_{\eps,\lambda,\beta;\omega_a}^{(d)}(Q,\phi)$ \quad\eqref{eq:fixedenergy}
&
Fixed $\eps,\lambda,\beta>0$ and $\omega_a\geq0$.
\\
\addlinespace

Sharp-interface limit\newline
Theorem~\ref{thm:main}
&
$F_{\eps,\lambda}^{(d)}\xrightarrow{\Gamma}F_\lambda^{(d)}$ \quad\eqref{eq:limit} \newline
$(Q_\eps,\phi_\eps)\to(Q,\chi_E)$ in $L^2\times L^1$. & $\eps\to0$ with $\beta>0$ and $\beta=o(\eps^2)$. Fixed $\lambda>0$ and $\omega_a\geq0$.
\\
\addlinespace

Small-droplet limit\newline
Proposition~\ref{ri:prop:constant-reduction}
&
$(Q^*,E^*)$ minimizes
$\displaystyle\int_{\partial^*E}\tau(Q,\nu_E)\,d\mathcal H^{d-1}$
over $Q\in\Szero^d$ and $E\in\mathcal D_v(U)$
\quad\eqref{ri:eq:regular-ct}.
&
$\lambda\to0$ with $\omega_a>0$ and the localization cube $U$ fixed.
\\
\addlinespace

Strong anchoring\newline
Proposition~\ref{ri:prop:amplitude-strong}
&
$\displaystyle Q_\eta^*\in\operatorname*{argmin}_{Q\in\Szero^d}|\mathcal W_Q|$ \quad\eqref{ri:eq:constant-minimum}
\newline
$\displaystyle E=x_0+E_{Q_\eta^*}$, with $E_{Q_\eta^*}$
given by \eqref{ri:eq:wulff-equality}.
&
$E\subset\R^d$, $|E|=v$. As $\omega_a\to\infty$, the minimizing tensors approach the set of full-amplitude uniaxial states.
\\
\bottomrule
\end{tabular}
\end{table}

Proposition~\ref{prop:wulff-reduction} shows that the localized and full-space minima agree whenever a full-space Wulff minimizer of volume $v$ can be translated into $U$.

\section{Existence of diffuse minimizers}\label{sec:existence}

We work with the dimensionless energy \eqref{eq:fixedenergy} and the admissible class \eqref{eq:generaladmissible}.

\begin{theorem}\label{thm:existence}
Let $d\in\{2,3\}$, $0<v<|\Omega_{\Lbox}|$, $\eps,\lambda,\beta>0$, and $\omega_a\geq0$. Then $F_{\eps,\lambda,\beta;\omega_a}^{(d)}$ attains its minimum on $\mathcal A_v^{(d)}$. Every bounded-energy sequence in $\mathcal A_v^{(d)}$ has a subsequence that converges weakly in $H^1\times H^2$ and strongly in $L^4\times H^1$ to a pair in $\mathcal A_v^{(d)}$.
\end{theorem}

Lemma~\ref{lem:coercivity} gives the $H^1$ bound for $Q$ once $\phi$ is bounded in $L^2$. Lemma~\ref{lem:anchoringcontinuity} gives continuity of the anchoring term under strong convergence of $Q$ in $L^4$ and of $\nabla\phi$ in $L^2$. For fixed $\eps,\beta>0$, the mixing term \eqref{eq:mixing} and the Willmore term \eqref{eq:willmore} give a uniform $H^2(\Omega)$ bound on the phase fields of a minimizing sequence. The compact embedding $H^2(\Omega)\hookrightarrow H^1(\Omega)$ then yields, along a subsequence, strong convergence of $\nabla\phi_j$ to $\nabla\phi$ in $L^2(\Omega)$.

\begin{lemma}[Tensor coercivity]\label{lem:coercivity}
There exist constants $c_b>0$ and $K_b\geq0$ such that $V_d(Q)\geq c_b|Q|^2-K_b$. Set $d_*=\omega_vL_{\rm void}/(1+\omega_vL_{\rm void})$ and $m_*=c_b\omega_v/(c_b+\omega_v)$. Then
\begin{equation}\label{eq:sharedcoercivity}
    \frac{d_*}{2\lambda}\|\nabla Q\|_{L^2(\Omega)}^2+\lambda m_*\|Q\|_{L^2(\Omega)}^2\leq \B_\lambda^{\rm diff}(Q,\phi)+\lambda K_b\|\phi\|_{L^2(\Omega)}^2
\end{equation}
for every $(Q,\phi)\in\mathcal A_v^{(d)}$.
\end{lemma}

\begin{proof}
In both dimensions, $V_d(Q)=\frac14|Q|^4+O(|Q|^3)$ as $|Q|\to\infty$. Hence $V_d(Q)\geq c_b|Q|^2-K_b$ for suitable $c_b>0$ and $K_b\geq0$.

For $a,b>0$ and $t\in\R$, we have
\[
    at^2+b(1-t)^2\geq\frac{ab}{a+b}.
\]
Taking $(a,b)=(1,\omega_vL_{\rm void})$ gives the lower bound $d_*$ for the elastic weight. Taking $(a,b)=(c_b,\omega_v)$ gives
\[
    \phi^2 V_d(Q)+\omega_v(1-\phi)^2|Q|^2\geq m_*|Q|^2-K_b\phi^2.
\]
Integrating these bounds in \eqref{eq:bulkdiffuse} yields \eqref{eq:sharedcoercivity}.
\end{proof}

\begin{lemma}[Continuity of anchoring]\label{lem:anchoringcontinuity}
If $Q_j\to Q$ in $L^4(\Omega;\Szero^d)$ and $p_j\to p$ in $L^2(\Omega;\R^d)$, then $b_d(Q_j,p_j)\to b_d(Q,p)$ in $L^1(\Omega)$.
\end{lemma}

\begin{proof}
For $Q,R\in\Szero^d$ and $p,q\in\R^d$, we have
\begin{equation}\label{eq:anchoringpointwise}
\begin{aligned}
    |b_d(Q,p)-b_d(Q,q)|&\leq 3(|Q|+s_+/d)^2|p-q|,\\
    |b_d(Q,p)-b_d(R,p)|&\leq (|Q|+|R|+2s_+/d)|Q-R|\,|p|.
\end{aligned}
\end{equation}
For $p\ne0$, differentiation of \eqref{eq:dancho} gives $|\nabla_p b_d(Q,p)|\leq 3(|Q|+s_+/d)^2$. Integrating the gradient bound along the segment joining $p$ and $q$ and using continuity at the origin gives the first estimate in \eqref{eq:anchoringpointwise}. The second estimate follows from the identity $|a|^2-|b|^2=(a-b)\cdot(a+b)$ and the Cauchy--Schwarz inequality, with $a=(Q+s_+I/d)p$ and $b=(R+s_+I/d)p$.

Adding and subtracting $b_d(Q_j,p)$, we obtain
\[
    \|b_d(Q_j,p_j)-b_d(Q,p)\|_{L^1}\leq C\bigl(\|p_j-p\|_{L^2}+\|Q_j-Q\|_{L^4}\|p\|_{L^2}\bigr)\to 0
\]
by \eqref{eq:anchoringpointwise} and H\"older's inequality, with $C$ independent of $j$ since $(Q_j)$ is bounded in $L^4$.
\end{proof}

\begin{proof}[Proof of Theorem~\ref{thm:existence}]
\emph{Compactness.}
Let $(Q_j,\phi_j)$ be a bounded-energy sequence in $\mathcal A_v^{(d)}$. The mixing energy controls $\nabla\phi_j$ in $L^2$. Since the phase mass is fixed, Poincar\'e's inequality bounds $\phi_j$ in $H^1$. Since $W'$ has cubic growth and $H^1(\Omega)\hookrightarrow L^6(\Omega)$ for $d\leq3$, the sequence $W'(\phi_j)$ is bounded in $L^2(\Omega)$. With $\eps$ and $\beta>0$ fixed, the energy bound and \eqref{eq:willmore} also bound $\eps^2L\Delta\phi_j-W'(\phi_j)$ in $L^2(\Omega)$. Hence,
\[
    \eps^2 L\|\Delta\phi_j\|_{L^2}\leq \|\eps^2 L\Delta\phi_j-W'(\phi_j)\|_{L^2}+\|W'(\phi_j)\|_{L^2}\leq C,
\]
where $C$ is independent of $j$. The periodic elliptic estimate therefore bounds $\phi_j$ in $H^2$, and Lemma~\ref{lem:coercivity} bounds $Q_j$ in $H^1$.

Using weak compactness and the compact embeddings $H^1(\Omega)\Subset L^4(\Omega)$ and $H^2(\Omega)\Subset H^1(\Omega)\cap C^0(\Omega)$ for $d\in\{2,3\}$, we may pass to a subsequence such that
\[
    Q_j\rightharpoonup Q \text{ in } H^1,\quad Q_j \to Q \text{ in } L^4,\quad \phi_j \rightharpoonup \phi \text{ in } H^2,\quad \phi_j \to \phi \text{ in } H^1 \text{ and uniformly}.
\]
The limit belongs to $\mathcal A_v^{(d)}$, since $\Szero^d$ is closed and the phase mass passes to the limit.

\emph{Passage to the limit.}
The admissible pair $(0,v/|\Omega|)$ has finite energy. Let $(Q_j,\phi_j)$ be a minimizing sequence and take a subsequence with the convergences above and with $Q_j\to Q$ almost everywhere.

Set $w(t)=t^2+\omega_vL_{\rm void}(1-t)^2$. Since $\sqrt{w(\phi_j)}\to\sqrt{w(\phi)}$ uniformly and $\nabla Q_j\rightharpoonup\nabla Q$ in $L^2$, we have
\[
    \sqrt{w(\phi_j)}\,\nabla Q_j\rightharpoonup \sqrt{w(\phi)}\,\nabla Q\quad\text{in }L^2.
\]
Weak lower semicontinuity of the squared $L^2$ norm gives the lower bound for the elastic term. Since the nonnegative densities $\lambda\phi_j^2 V_d(Q_j)$ and $\lambda\omega_v(1-\phi_j)^2|Q_j|^2$ converge almost everywhere to their respective limits, Fatou's lemma gives the lower bound for each potential term. The mixing energy converges by strong convergence in $H^1$ and uniform convergence of $\phi_j$.

Since $Q_j\to Q$ in $L^4$ and $\nabla\phi_j\to\nabla\phi$ in $L^2$, Lemma~\ref{lem:anchoringcontinuity} gives $b_d(Q_j,\nabla\phi_j)\to b_d(Q,\nabla\phi)$ in $L^1$.

Finally, $W'(\phi_j)\to W'(\phi)$ in $L^2$ by uniform convergence, and $\Delta\phi_j\rightharpoonup\Delta\phi$ in $L^2$. Hence
\[
    D_\eps(\phi)\leq\liminf_{j\to\infty}D_\eps(\phi_j)
\]
by weak lower semicontinuity of the squared $L^2$ norm. Combining these estimates shows that $(Q,\phi)$ attains the minimum.
\end{proof}

\section{Sharp-interface limit}\label{sec:sharp}
\subsection{The joint sharp-interface limit}

Fix $d\in\{2,3\}$, the periodic box, the phase mass, and the coefficients of Section~\ref{sec:dimensionalextension} other than $\eps$ and $\beta$.  We allow the Willmore coefficient $\beta=\beta(\eps)>0$ to depend on $\eps$ and write $F_{\eps,\lambda}^{(d)}=F_{\eps,\lambda,\beta;\omega_a}^{(d)}$. We equip the space
\begin{equation}\label{eq:sharp-space}
    X=L^2(\Omega;\Szero^d)\times L^1(\Omega)
\end{equation}
with the strong product topology.

Compactness and the lower bound hold for any positive choice of $\beta(\eps)$. For the upper bound we assume
\begin{equation}\label{eq:scale}
    \frac{\beta}{\eps^2}\to0\qquad\text{as }\eps\to0.
\end{equation}
The scaling in \eqref{eq:scale} comes from the recovery construction. On a rescaled cell, the change of variables
$x=x_0+\eps O_\nu y$ gives
\[
    \eps^2 L\Delta_x\phi_\eps-W'(\phi_\eps)=L\Delta_y u-W'(u).
\]
For each fixed recovery accuracy, the right-hand side is bounded on the chosen cell. The change of variables scales the cell volume by $\eps^d$ and the interfacial area by $\eps^{d-1}$. With the prefactor $1/(2\eps^3)$ in \eqref{eq:willmore}, the contribution to $D_\eps$ is $O(\eps^{-2})$ per unit interfacial area. Proposition~\ref{prop:poly} gives the global bound $D_\eps(\phi_\eps)\leq C_\delta\eps^{-2}$. For fixed $\delta$, \eqref{eq:scale} then yields $\beta D_\eps(\phi_\eps)\to0$.

For $t\in[0,1]$, set
\begin{equation}\label{eq:phase-weight}
    g(t)=\omega_p\sqrt{2LW(t)}=\omega_p\sqrt{2L}\,t(1-t),\qquad\sigma=\int_0^1 g(t)\,dt=\frac{\omega_p\sqrt{2L}}{6}.
\end{equation}
At phase level $t$, the mixing term gives the lower bound $g(t)|p|$ for a phase gradient $p$, and anchoring contributes $\omega_a b_d(Q,p)$. For $\alpha\geq 0$, set
\[
    f_\alpha(Q,p)=\alpha|p|+\omega_a b_d(Q,p).
\]
The surface tension is obtained by relaxing this cost in $p$ at each phase level and integrating across the transition:
\begin{equation}\label{eq:falpha}
    h_\alpha^{(d)}(Q,\cdot)=f_\alpha(Q,\cdot)^{**},\qquad\tau_d(Q,p)=\int_0^1 h_{g(t)}^{(d)}(Q,p)\,dt.
\end{equation}
Here ${}^{**}$ denotes the lower semicontinuous convex envelope in $p$.

For a finite-perimeter set $E\subset\Omega$, write $D\chi_E=-\nu_E\mathcal H^{d-1}\lfloor\partial^*E$, where $\partial^*E$ is the reduced boundary and $\nu_E$ is the measure-theoretic outward normal. For $Q\in H^1(\Omega;\Szero^d)$, its precise representative $\widetilde Q$ is defined $\mathcal H^{d-1}$-a.e.\ on $\partial^*E$; see \cite[Theorem~2.6]{BBCM} and \cite[Section~4.8]{EG}. The bulk energy is
\begin{equation}\label{eq:bulk}
    \B_\lambda^{(d)}(Q,E)=\int_E\left(\frac{|\nabla Q|^2}{2\lambda}+\lambda V_d(Q)\right)\dd+\omega_v\int_{\Omega\setminus E}\left(\frac{L_{\rm void}|\nabla Q|^2}{2\lambda}+\lambda|Q|^2\right)\dd.
\end{equation}

\begin{theorem}[Sharp-interface limit and minimizers]\label{thm:main}
Assume \eqref{eq:scale}. In the strong product topology of $X$ from \eqref{eq:sharp-space}, the family $F_{\eps,\lambda}^{(d)}$ is asymptotically equicoercive and $\Gamma$-converges to $F_\lambda^{(d)}$, given by
\begin{equation}\label{eq:limit}
    F_\lambda^{(d)}(Q,\chi_E)=\B_\lambda^{(d)}(Q,E)+\int_{\partial^*E}\tau_d(\widetilde Q,\nu_E)\,d\mathcal H^{d-1}
\end{equation}
for $Q\in H^1(\Omega;\Szero^d)$ and sets $E$ satisfying $|E|=v$ and $\Per(E)<\infty$, and by $+\infty$ otherwise. The interface integral is allowed to be infinite.

The limit energy attains its minimum, and
\begin{equation}\label{eq:minimizerconclusion}
    \lim_{\eps\to0}\min_X F_{\eps,\lambda}^{(d)}=\min_X F_\lambda^{(d)}<\infty.
\end{equation}
If $\eps_j\downarrow0$, every sequence $(Q_j,\phi_j)\in X$ satisfying $F_{\eps_j,\lambda}^{(d)}(Q_j,\phi_j)-\min_X F_{\eps_j,\lambda}^{(d)}\to0$ has a subsequence converging in $X$ to a minimizer $(Q,\chi_E)$ of $F_\lambda^{(d)}$.
\end{theorem}
The following formula evaluates the relaxed density in \eqref{eq:falpha}. We use it in Section~\ref{sec:corner} to compute the geometry of the Wulff bodies.
\begin{proposition}[Explicit relaxed density]\label{prop:explicit-density}
For $Q\in\Szero^d$, set $M(Q)=Q+s_+I_d/d$ and $\mu(Q)=\min_{|e|=1}|M(Q)e|^2$. For every $\alpha>0$ and $\nu\in\mathbb S^{d-1}$,
\begin{equation}\label{eq:explicit-density}
    h_\alpha^{(d)}(Q,\nu)=
    \begin{cases}
        \alpha+\omega_a|M(Q)\nu|^2,&\omega_a|M(Q)\nu|^2\leq\alpha+2\omega_a\mu(Q),\\
        2\sqrt{\omega_a\bigl(\alpha+\omega_a\mu(Q)\bigr)\bigl(|M(Q)\nu|^2-\mu(Q)\bigr)},&\text{otherwise}.
    \end{cases}
\end{equation}
Positive one-homogeneity determines $h_\alpha^{(d)}(Q,p)$ for all $p\in\R^d$. The proof is given in Appendix~\ref{app:explicit-density}.
\end{proposition}

\begin{remark}[Convexification and integration]
Convexification in $p$ and integration over the phase levels do not commute in general. Indeed, since $\tau_d(Q,\cdot)$ is convex and bounded above by $f_\sigma(Q,\cdot)$,
\[
    \tau_d(Q,\cdot)=\int_0^1 f_{g(t)}(Q,\cdot)^{**}\,dt\leq\left(\int_0^1 f_{g(t)}(Q,\cdot)\,dt\right)^{**}=h_\sigma^{(d)}(Q,\cdot).
\]
The inequality can be strict even for a full-amplitude uniaxial tensor. For instance, let $Q=s_+(n\otimes n-I_d/d)$ with $n\in\mathbb S^{d-1}$ and suppose that $\omega_a s_+^2>3\sigma/2$. Since $\mu(Q)=0$ and $\max_{[0,1]}g=3\sigma/2$, \eqref{eq:explicit-density} and the strict concavity of the square root give
\[
    \tau_d(Q,n)=2s_+\sqrt{\omega_a}\int_0^1\sqrt{g(t)}\,dt<2s_+\sqrt{\omega_a\sigma}=h_\sigma^{(d)}(Q,n).
\]

\end{remark}

In the proof we fix $d$ and write $b$, $h_\alpha$, and $\tau$ for $b_d$, $h_\alpha^{(d)}$, and $\tau_d$, respectively. We also omit the superscript $(d)$ on the energies.

\subsection{Compactness}

\begin{lemma}[Compactness]\label{lem:compact}
Let $\eps\to0$, with $\beta>0$ arbitrary. Suppose that $(Q_\eps,\phi_\eps)\in\mathcal A_v^{(d)}$ and that $F_{\eps,\lambda}(Q_\eps,\phi_\eps)$ is uniformly bounded. Then, along a subsequence, $Q_\eps\rightharpoonup Q$ in $H^1$ and
\[
    (Q_\eps,\phi_\eps)\to(Q,\chi_E)\quad\text{in }L^4\times L^4\text{ and a.e.\ in }\Omega.
\]
Here $Q\in H^1(\Omega;\Szero^d)$ and $E$ is a set of finite perimeter in the torus with $|E|=v$.
\end{lemma}
\begin{proof}
Let $M_0=\sup_\eps F_{\eps,\lambda}(Q_\eps,\phi_\eps)<\infty$. Nonnegativity of the energy terms gives
\begin{equation}\label{eq:phasecoercivity}
    \int_\Omega W(\phi_\eps)\dd\le\frac{M_0\eps}{\omega_p}.
\end{equation}
Set $u_\eps=\min\{1,\max\{0,\phi_\eps\}\}$ and $\Psi(t)=\int_0^t g(s)\,ds$ on $[0,1]$. Truncation does not increase $S_\eps$. The chain rule and Young's inequality give
\[
    |D\Psi(u_\eps)|(\Omega)\leq\omega_p S_\eps(u_\eps)\leq M_0.
\]
By $BV$ compactness and strict monotonicity of $\Psi$, a subsequence of $u_\eps$ converges a.e. to some $u\in[0,1]$. Since $W(u_\eps)\leq W(\phi_\eps)$, \eqref{eq:phasecoercivity} gives $W(u)=0$ a.e. Thus $u=\chi_E$, with $\Psi(1)\Per(E)\leq M_0$ by lower semicontinuity.

The convergence $u_\eps\to\chi_E$ also holds in $L^4$ by dominated convergence. Since $|\phi_\eps-u_\eps|=\operatorname{dist}(\phi_\eps,[0,1])$
and $\operatorname{dist}(t,[0,1])^4\leq t^2(1-t)^2=W(t)$, \eqref{eq:phasecoercivity} gives $\|\phi_\eps-u_\eps\|_{L^4}\to0$. The mass constraint then yields $|E|=v$.

The $L^4$ convergence of $\phi_\eps$ gives a uniform $L^2$ bound. Hence \eqref{eq:sharedcoercivity} bounds $Q_\eps$ in $H^1(\Omega;\Szero^d)$. By weak compactness and $H^1\Subset L^4$ for $d\in\{2,3\}$, a further subsequence converges weakly in $H^1$ and strongly in $L^4$ to $Q\in H^1(\Omega;\Szero^d)$. Passing to a common subsequence gives a.e.\ convergence of both fields.
\end{proof}

\subsection{The lower bound}
\begin{theorem}[Lower bound]\label{thm:lower}
Let $\beta>0$ be arbitrary. If $(Q_\eps,\phi_\eps)\to(Q,\phi)$ in $X$, then
\[
    F_\lambda(Q,\phi)\leq \liminf_{\eps\to0}F_{\eps,\lambda}(Q_\eps,\phi_\eps).
\]
\end{theorem}

To prove the interfacial lower bound, we partition the range of $\phi_\eps$ into intervals so that $g(\phi_\eps)$ can be bounded from below by a constant on each corresponding layer. On each layer, we bound the energy from below by expressions linear in the phase gradient, using test fields that depend smoothly on $Q$. Integration by parts transfers the derivative from the truncated phase field to the test field, and taking the supremum over these fields in the limit recovers the relaxed density $h_\alpha$.

For $\alpha>0$, define
\[
    \mathcal P_\alpha(Q)=\{z\in\R^d:z\cdot p\leq f_\alpha(Q,p)\text{ for every }p\in\R^d\}.
\]
This is a compact, convex, symmetric set containing the closed ball of radius $\alpha$. Since $f_\alpha(Q,\cdot)$ is positively one-homogeneous, its convex envelope is the support function of $\mathcal P_\alpha(Q)$:
\[
    h_\alpha(Q,p)=\max_{z\in\mathcal P_\alpha(Q)}z\cdot p.
\]

\begin{lemma}[Smooth representation of the support function]
\label{lem:selectors}
Fix $\alpha>0$. There exists a sequence of smooth, compactly supported maps $a_j:\Szero^d\to\R^d$, $j\geq0$, with $a_0\equiv0$. For each $j\geq0$ and every $Q\in\Szero^d$, we have $a_j(Q)\in\mathcal P_\alpha(Q)$. For every $(Q,p)\in\Szero^d\times\R^d$,
\[
    h_\alpha(Q,p)=\sup_{j\geq0}a_j(Q)\cdot p.
\]
\end{lemma}
\begin{proof}
By \eqref{eq:anchoringpointwise}, for $|Q|,|Q_0|\leq S$,
\begin{equation}\label{eq:f-alpha-Q}
    |f_\alpha(Q,p)-f_\alpha(Q_0,p)|\leq K_S|Q-Q_0|\,|p|.
\end{equation}
Since $f_\alpha\geq\alpha|p|$, convexification gives
\[
    (1-\delta)h_\alpha(Q_0,p)\leq h_\alpha(Q,p)\leq(1+\delta)h_\alpha(Q_0,p),\qquad \delta=K_S|Q-Q_0|/\alpha<1.
\]
The support-function representation also gives local uniform Lipschitz continuity in $p$, so $h_\alpha$ is jointly continuous.

Fix $(Q_0,p_0)\in\Szero^d\times\mathbb S^{d-1}$ and choose $z_0\in\mathcal P_\alpha(Q_0)$ with $z_0\cdot p_0=h_\alpha(Q_0,p_0)$. For $0<\eta<1$, \eqref{eq:f-alpha-Q} gives
\[
    f_\alpha(Q,p)-(1-\eta)z_0\cdot p\geq(\eta\alpha-K_S|Q-Q_0|)|p|.
\]
Thus $(1-\eta)z_0$ remains feasible in a neighborhood of $Q_0$. Choose a cutoff $\chi\in C_c^\infty(\Szero^d)$ supported in this neighborhood, with $0\leq\chi\leq1$ and $\chi\equiv1$ near $Q_0$. By convexity and $0\in\mathcal P_\alpha(Q)$, the map $a(Q)=\chi(Q)(1-\eta)z_0$ is feasible for every $Q$, and $a(Q_0)\cdot p_0=(1-\eta)h_\alpha(Q_0,p_0)$.

For each $n\geq1$, choose $\eta$ at each $(Q_0,p_0)$ so that $a(Q_0)\cdot p_0>h_\alpha(Q_0,p_0)-1/n$. By continuity, these inequalities hold on open neighborhoods, which form a cover of $\Szero^d\times\mathbb S^{d-1}$. Take a countable subcover for each $n$ and collect the associated maps together with $a_0=0$. Their supremum agrees with $h_\alpha$ on the unit sphere and hence, by positive one-homogeneity, on all of $\R^d$.
\end{proof}

\begin{lemma}[Boundary duality]\label{lem:boundaryduality}
For $Q\in H^1(\Omega;\Szero^d)$ and a set $E$ of finite perimeter,
\begin{equation}\label{eq:boundarydual}
    \int_{\partial^*E}h_\alpha(\widetilde Q,\nu_E)\,d\mathcal H^{d-1}=\sup_\xi\left(-\int_E\Div(\xi(x,Q(x)))\dd\right).
\end{equation}
The supremum is taken over fields of the form
\[
    \xi(x,Q)=\sum_{j=0}^N\theta_j(x)a_j(Q),
\]
where the coefficients $\theta_j\in C^\infty_{\rm per}(\Omega)$ form a smooth periodic partition of unity on $\Omega$, with $\theta_j\geq0$ and $\sum_{j=0}^N\theta_j=1$.

\end{lemma}

\begin{proof}
By the Sobolev chain rule, the field $Z(x)=\xi(x,Q(x))$ belongs to $H^1(\Omega;\R^d)\cap L^\infty(\Omega;\R^d)$. Its precise representative on $\partial^*E$ is $\xi(x,\widetilde Q(x))$, by the continuity in $x$ and the Lipschitz bound in $Q$.

For a smooth periodic field, the $BV$ product rule gives
\begin{equation}\label{eq:BVproduct}
    \Div(\chi_E \xi(x,Q(x)))=\chi_E\Div \xi(x,Q(x))\,\mathcal L^d+\xi(x,\widetilde Q(x))\cdot D\chi_E.
\end{equation}
For bounded $H^1$ fields, the same identity follows by periodic mollification. The mollifications converge in $H^1$, are uniformly bounded in $L^\infty$, and converge to $\xi(x,\widetilde Q(x))$ at $\mathcal H^{d-1}$-almost every point of $\partial^*E$. Thus the bulk term passes to the limit by the $H^1$ convergence, and the boundary term by dominated convergence with respect to $|D\chi_E|$. Integrating on the torus yields
\[
    -\int_E\Div\bigl(\xi(x,Q(x))\bigr)\dd=\int_{\partial^*E}\xi(x,\widetilde Q)\cdot(-\nu_E)\,d\mathcal H^{d-1}.
\]
Since $\xi(x,\widetilde Q)\in\mathcal P_\alpha(\widetilde Q)$, the support-function representation and symmetry give
\[
    \xi(x,\widetilde Q)\cdot(-\nu_E)\leq h_\alpha(\widetilde Q,-\nu_E)=h_\alpha(\widetilde Q,\nu_E).
\]
This proves one inequality in \eqref{eq:boundarydual}.

For the reverse inequality, set
\[
    q_N(x)=\max_{0\leq j\leq N} a_j(\widetilde Q(x))\cdot(-\nu_E(x)).
\]
Partition $\partial^*E$ by the least index attaining this maximum. By inner regularity, for any $\delta>0$ we can choose disjoint compact subsets $K_j$ of the partition sets whose union leaves boundary measure less than $\delta$. For $j\geq1$, take smooth cutoffs $\theta_j\in[0,1]$ equal to one on $K_j$, with disjoint supports avoiding $K_0$, and set $\theta_0=1-\sum_{j=1}^N\theta_j$. The resulting boundary integrand equals $q_N$ on $\bigcup_j K_j$. On the complement, their difference is bounded by $2\max_{0\leq j\leq N}\|a_j\|_{L^\infty(\Szero^d)}$. Letting $\delta\downarrow0$, the supremum in \eqref{eq:boundarydual} is therefore at least $\int_{\partial^*E}q_N\,d\mathcal H^{d-1}$. Since $a_0=0$, Lemma~\ref{lem:selectors} gives $0\leq q_N\uparrow h_\alpha(\widetilde Q,\nu_E)$, and monotone convergence gives the reverse inequality even if the integral is infinite.
\end{proof}

\begin{proof}[Proof of Theorem~\ref{thm:lower}]
If the lower limit is infinite, the claim is immediate. Otherwise, choose a subsequence attaining it and write $(Q_j,\phi_j)=(Q_{\eps_j},\phi_{\eps_j})$. Lemma~\ref{lem:compact} gives $\phi=\chi_E$ with $|E|=v$ and $\Per(E)<\infty$, as well as weak $H^1$ convergence of $Q_j$ and a.e. convergence of both fields.

\emph{Tensor energy.}
Set $w_j=\phi_j^2+\omega_vL_{\rm void}(1-\phi_j)^2$ and $w=\chi_E+\omega_vL_{\rm void}\chi_{E^c}$. Then $w_j\geq d_*>0$ and $w_j\to w$ a.e. Integrate $w_j|\nabla Q_j|^2\geq2\nabla Q_j\cdot Z-|Z|^2/w_j$ with $Z=w\nabla Q$. Weak convergence of $\nabla Q_j$ and dominated convergence of $|Z|^2/w_j$ give
\[
    \int_\Omega w|\nabla Q|^2\dd\leq\liminf_{j\to\infty}\int_\Omega w_j|\nabla Q_j|^2\dd.
\]
Together with Fatou's lemma for $\lambda\phi_j^2 V_d(Q_j)$ and $\lambda\omega_v(1-\phi_j)^2|Q_j|^2$, this yields
\[
    \liminf_{j\to\infty}\B_\lambda^{\rm diff}(Q_j,\phi_j)\geq\B_\lambda(Q,E).
\]

\emph{One phase layer.}
Fix an interval $I=[t_-,t_+]\subset(0,1)$ and set $\alpha=\min_I g$ and $v_j=\min\{|I|,(\phi_j-t_-)_+\}$. The chain rule gives $\nabla v_j=\mathbf 1_{\{t_-<\phi_j<t_+\}}\nabla\phi_j$ a.e. Since $\phi_j\to\chi_E$ a.e. and $0\leq v_j\leq|I|$, we have $v_j\to |I|\chi_E$ in $L^2(\Omega)$. On the layer $\{t_-<\phi_j<t_+\}$, Young's inequality gives
\begin{equation}\label{eq:layeryoung}
    \omega_p\left(\frac{\eps_j L}{2}|\nabla\phi_j|^2+\frac{W(\phi_j)}{\eps_j}\right)\geq g(\phi_j)|\nabla\phi_j|\geq \alpha|\nabla\phi_j|.
\end{equation}

Fix a test field $\xi$ from Lemma~\ref{lem:boundaryduality}. By the Lipschitz bound in $Q$ and the chain rule, $\xi(\cdot,Q_j)\to\xi(\cdot,Q)$ in $L^2$ and the sequence is bounded in $H^1$, so its divergences converge weakly in $L^2$. Since $v_j\to |I|\chi_E$ strongly in $L^2$, feasibility and periodic integration by parts give
\[
    \liminf_{j\to\infty}\int_\Omega f_\alpha(Q_j,\nabla v_j)\dd\geq \lim_{j\to\infty}\left(-\int_\Omega v_j\Div(\xi(x,Q_j))\dd\right)= -|I|\int_E\Div(\xi(x,Q))\dd.
\]
Taking the supremum over $\xi$ and using Lemma~\ref{lem:boundaryduality} gives
\[
    \liminf_{j\to\infty}\int_\Omega f_\alpha(Q_j,\nabla v_j)\dd\geq |I|\int_{\partial^*E}h_\alpha(\widetilde Q,\nu_E)\,d\mathcal H^{d-1}.
\]

\emph{Summing the layers.}
Fix $0<\eta<1/2$ and partition $[\eta,1-\eta]$ into intervals $I$. For each $I$, use the preceding construction with $\alpha_I=\min_I g$. The active layers are disjoint. By \eqref{eq:layeryoung}, their mixing and anchoring costs bound the sum of the layer integrals. Consequently,
\[
    \liminf_{j\to\infty}\left(\omega_p S_{\eps_j}(\phi_j)+\omega_a\int_\Omega b(Q_j,\nabla\phi_j)\dd\right)\geq\int_{\partial^*E}\sum_I |I|\,h_{\alpha_I}(\widetilde Q,\nu_E)\,d\mathcal H^{d-1}.
\]
Convexification preserves the comparison
\[
    \frac{\alpha'}{\alpha}h_\alpha\leq h_{\alpha'}\leq h_\alpha,\qquad 0<\alpha'\leq\alpha.
\]
For fixed $(Q,p)$, this comparison shows that $\alpha\mapsto h_\alpha(Q,p)$ is nondecreasing and continuous on $(0,\infty)$. Along nested partitions of $[\eta,1-\eta]$ with mesh tending to zero, the minimum of $g$ on the interval containing $t$ increases to $g(t)$ for almost every $t$. The corresponding values of $h_\alpha(\widetilde Q,\nu_E)$ therefore increase to $h_{g(t)}(\widetilde Q,\nu_E)$. Applying monotone convergence first to the layer sums and then as $\eta\downarrow0$, we obtain
\[
    \liminf_{j\to\infty}\left(\omega_p S_{\eps_j}(\phi_j)+\omega_a\int_\Omega b(Q_j,\nabla\phi_j)\dd\right)\geq \int_{\partial^*E}\tau(\widetilde Q,\nu_E)\,d\mathcal H^{d-1}.
\]
Adding the tensor energy lower bound and using $\beta_{\eps_j}D_{\eps_j}(\phi_j)\geq0$ proves the theorem.
\end{proof}

\subsection{The upper bound}

We first fix the tensor value $Q$ and the interface normal $\nu$. The cell construction has two steps. A one-dimensional profile optimizes the transition speed for the convexified gradient cost. Local perturbations of this profile then recover the same cost for the original density. For $Q\in\Szero^d$, set
\begin{equation}\label{eq:CR}
    C_Q(p)=\frac{\omega_pL}{2}|p|^2+\omega_a b(Q,p).
\end{equation}
For every $c>0$, we claim that
\begin{equation}\label{eq:perspective}
    \inf_{r>0}\frac{c+C_Q^{**}(rp)}r=h_{\sqrt{2c\omega_pL}}(Q,p).
\end{equation}
The left-hand side equals
\[
    J(p)=\inf_{s>0}\{cs+sC_Q^{**}(p/s)\}.
\]
Joint convexity of the perspective implies convexity of $J$, and
\[
    0\leq J(p)\leq\inf_{s>0}\left\{cs+\frac{\omega_pL}{2s}|p|^2\right\}+\omega_a b(Q,p)=f_{\sqrt{2c\omega_pL}}(Q,p).
\]
Thus $J$ is finite and continuous, and $J\leq h_{\sqrt{2c\omega_pL}}$. Conversely, Young's inequality and convexification give
\[
    c+C_Q(p)\geq f_{\sqrt{2c\omega_pL}}(Q,p),\quad c+C_Q^{**}(rp)\geq h_{\sqrt{2c\omega_pL}}(Q,rp)=r h_{\sqrt{2c\omega_pL}}(Q,p).
\]
Dividing by $r$ and taking the infimum proves \eqref{eq:perspective}. For fixed $Q$, the rescaled mixing and anchoring density is $\omega_p W(u)+C_Q(\nabla u)$. Since gradient oscillations can lower the cost at a prescribed mean gradient, we first construct a planar profile using the convexified cost $C_Q^{**}$.

For $u(y)=U(y\cdot\nu)$ with $U'>0$ on the transition from $0$ to $1$, the substitution $t=U(z)$ and $r(t)=U'(U^{-1}(t))$ gives
\[
    \int_\R \bigl(\omega_p W(U)+C_Q^{**}(U'\nu)\bigr)\,dz=\int_0^1 \frac{\omega_p W(t)+C_Q^{**}(r(t)\nu)}{r(t)}\,dt.
\]
By \eqref{eq:perspective}, the infimum of the integrand over $r>0$ is $h_{g(t)}(Q,\nu)$. Hence, for $\delta>0$ and $0<\eta<1/2$, continuity and compactness give a positive piecewise constant speed on $[\eta,1-\eta]$ satisfying
\[
    \frac{\omega_p W(t)+C_Q^{**}(r(t)\nu)}{r(t)}\leq h_{g(t)}(Q,\nu)+\frac{\delta}{3}.
\]

Define the central transition by $z=\int_\eta^{U(z)}r(t)^{-1}\,dt$. Join it linearly to $0$ and $1$ over unit intervals and extend it by constants. Because $W(U)=O(\eta^2)$ and $U'=\eta$ on the joins, their energy is $O(\eta)\leq\delta/3$ for $\eta$ sufficiently small. Mollifying with energy error at most $\delta/3$ gives a smooth monotone profile with constant tails satisfying
\begin{equation}\label{eq:cellprofile}
    \int_\R \bigl(\omega_p W(U)+C_Q^{**}(U'\nu)\bigr)\,dz\leq \int_\eta^{1-\eta}h_{g(t)}(Q,\nu)\,dt+\delta\leq \tau(Q,\nu)+\delta.
\end{equation}

The following lemma recovers the relaxed cost using the original
density $C_Q$ through small perturbations supported away from the wells.
\begin{lemma}\label{lem:laminate}
Let $U$ be smooth on a bounded rectangular cell and let $O$ be open and compactly contained in the cell, with $\eta\leq U\leq1-\eta$ on $\overline O$ for some $\eta>0$. For every $\delta>0$ there exists $\psi\in C_c^\infty(O)$, with arbitrarily small supremum norm, such that $0\leq U+\psi\leq1$ on $O$ and
\[
    \int_O\bigl(\omega_pW(U+\psi)+C_Q(\nabla U+\nabla\psi)\bigr)\,dy\leq\int_O\bigl(\omega_pW(U)+C_Q^{**}(\nabla U)\bigr)\,dy+\delta.
\]
The same conclusion holds for the densities composed with an orthogonal map.
\end{lemma}
The proof is given in Appendix~\ref{app:laminate-proof}.

To prepare for gluing the cells along polyhedral interfaces, we use a mollified planar step as their common boundary profile. Fix a nonnegative radial $\rho\in C_c^\infty(B_1(0))$ with $\int_{\R^d}\rho\,dy=1$, and set
\[
    \rho_\eps(y)=\eps^{-d}\rho(y/\eps),\qquad U_b(z)=\int_{\{y_d<z\}}\rho(y)\,dy.
\]
We use the same scaled kernel for periodic convolution.
\begin{proposition}[Smooth cells]\label{prop:cell}
For every $Q$, unit vector $\nu$, and $\delta>0$, there are $T>4$ and $H>2$ and a smooth $u:\overline{\mathcal C}\to[0,1]$, where $\mathcal C=(0,T)^{d-1}\times(-H,H)$, such that $u=U_b(z)$ near $\partial\mathcal C$ and
\begin{equation}\label{eq:cellenergy}
    \frac1{T^{d-1}}\int_{\mathcal C}\bigl(\omega_pW(u)+C_Q(O_\nu\nabla u)\bigr)\,dy\leq\tau(Q,\nu)+\delta.
\end{equation}
Here $O_\nu$ is orthogonal and $O_\nu e_d=\nu$.
\end{proposition}
\begin{proof}
Choose $U$ by \eqref{eq:cellprofile} with error $\delta/3$ and take $H>2$ large enough that $U$ and $U_b$ agree near $z=\pm H$. Let $\chi_T$ be a smooth cutoff on $(0,T)^{d-1}$, equal to 0 near its boundary and to 1 on $[1,T-1]^{d-1}$, with values in $[0,1]$ and a gradient bound independent of $T$. Set
\[
    V(y)=\chi_T(y')U(z)+(1-\chi_T(y'))U_b(z),\qquad O=(2,T-2)^{d-1}\times\{z:\eta<U(z)<1-\eta\}.
\]
Then $V=U$ on $O$ and $V=U_b$ near $\partial\mathcal C$. Moreover,
\[
    \frac{1}{T^{d-1}}\int_{\mathcal C\setminus O}\bigl(\omega_p W(V)+C_Q(O_\nu\nabla V)\bigr)\,dy \leq \frac{C}{T}+\int_{\substack{z\in(-H,H)\\ U(z)\leq\eta\ \text{or}\ U(z)\geq1-\eta}}\bigl(\omega_p W(U(z))+C_Q(U'(z)\nu)\bigr)\,dz .
\]
Here $C$ is independent of $T$ and $\eta$ for fixed $U$ and $H$. For the fixed profile $U$, the integral over the profile tails tends to zero as $\eta\downarrow0$ by dominated convergence. Indeed, $W(U)=0$ and $U'=0$ a.e.\ on $\{U=0\}\cup\{U=1\}$, and $C_Q(0)=0$. Choose $\eta$ so that this integral is below $\delta/6$, and then choose $T>4$ so that $C/T<\delta/6$. The energy outside $O$ per unit cross-sectional area is therefore below $\delta/3$.

On $O$, we have $V=U(z)$. Applying Lemma~\ref{lem:laminate} to the rotated density with error $\delta T^{d-1}/3$ gives $\psi\in C_c^\infty(O)$ such that $u=V+\psi$ takes values in $[0,1]$ and
\begin{align*}
    &\frac{1}{T^{d-1}}\int_O\bigl(\omega_p W(u)+C_Q(O_\nu\nabla u)\bigr)\,dy\leq\frac{1}{T^{d-1}}\int_O\bigl(\omega_p W(U)+C_Q^{**}(U'\nu)\bigr)\,dy+\frac{\delta}{3}\\
    &\qquad\leq\int_{\mathbb R}\bigl(\omega_p W(U)+C_Q^{**}(U'\nu)\bigr)\,dz+\frac{\delta}{3}\leq \tau(Q,\nu)+\frac{2\delta}{3}.
\end{align*}
Since $\psi$ is compactly supported in $O$, we have $u=U_b$ near $\partial\mathcal C$. Adding the bound $\delta/3$ on $\mathcal C\setminus O$ gives \eqref{eq:cellenergy}.
\end{proof}

We next place these cells along polyhedral interfaces. To control the variation of $Q$, we use the following properties of $\tau$. The continuity of $h_\alpha$ and dominated convergence imply continuity of $\tau$. It is even, convex, and positively one-homogeneous in its second variable, with
\begin{equation}\label{eq:taubounds}
    \sigma|p|\leq\tau(Q,p)\leq\left(\sigma+\omega_a\left(|Q|+\frac{s_+}{d}\right)^2\right)|p|.
\end{equation}

\begin{proposition}[Recovery at polyhedral targets]\label{prop:poly}
Assume \eqref{eq:scale}. Let $P\subset\Omega$ be polyhedral with $|P|=v$, and let $Q\in C^\infty(\Omega;\Szero^d)$. For every $\delta>0$, there exist phase fields $\phi_\eps\in C^\infty_{\rm per}(\Omega;[0,1])$ of mass $v$ such that $\phi_\eps\to \chi_P$ in $L^1(\Omega)$ and 
\[
   \limsup_{\eps\to0}F_{\eps,\lambda}(Q,\phi_\eps)\leq F_\lambda(Q,\chi_P)+\delta.
\]
For all sufficiently small $\eps$, $D_\eps(\phi_\eps)\leq C_\delta\eps^{-2}$ for some $C_\delta>0$ independent of $\eps$.
\end{proposition}
\begin{proof}
Set $\gamma=\delta/[6(1+\Per(P))]$. For each face of $P$ with inward normal $\nu$ and each point $x_0$ in its closure, Proposition~\ref{prop:cell} gives a cell $\mathcal C$ and a smooth profile $u$ with $u=U_b(z)$ near $\partial\mathcal C$ and
\[
    \frac{1}{T^{d-1}}\int_{\mathcal C}\bigl(\omega_p W(u)+C_{Q(x_0)}(O_\nu\nabla u)\bigr)\,dy\leq \tau(Q(x_0),\nu)+\gamma.
\]

For the fixed cell $(\mathcal C,u)$, \eqref{eq:anchoringpointwise} and continuity of $\tau$ give an open neighborhood $N_{x_0}$ of $x_0$ such that, for every $x\in N_{x_0}$,
\[
    2H\sup_{y\in\mathcal C}\bigl|C_{Q(x)}(O_\nu\nabla u(y))-C_{Q(x_0)}(O_\nu\nabla u(y))\bigr|\leq\gamma,\quad |\tau(Q(x),\nu)-\tau(Q(x_0),\nu)|\leq\gamma .
\]
Subdivide each face into finitely many polyhedral patches whose closures lie in their assigned neighborhoods $N_{x_0}$. For sufficiently small $\eps$, the corresponding cell prisms also lie in these neighborhoods.

Tile each patch by $(d-1)$-dimensional cubes of side $\eps T$, leaving a margin of width $C_\delta\eps$ so that the cell prisms are disjoint and stay within the flat-face regions. On the $k$th prism, for $y\in \mathcal C_k$, set $\widehat\phi_\eps(x_k+\eps O_{\nu_k}y)=u_k(y)$, and use $\widehat\phi_\eps=\rho_\eps*\chi_P$ elsewhere. Near each prism boundary, the inserted profile and the background convolution both equal $U_b(z/\eps)$, where $z$ is the signed distance to the face, positive inside $P$. Thus $\widehat\phi_\eps\in C^\infty(\Omega;[0,1])$.

Write $e_\eps$ for the mixing and anchoring energy density of $(Q,\widehat\phi_\eps)$. For each cell prism $\mathcal C_{\eps,k}$ with base $K_k$, rescaling multiplies the cell energy by $\eps^{d-1}$. Using the cell estimate, the two error bounds for $Q$, and the evenness of $\tau$, we obtain
\[
    \int_{\mathcal C_{\eps,k}} e_\eps\,dx\leq \int_{K_k}\tau(Q,\nu_P)\,d\mathcal H^{d-1}+3\gamma\,\mathcal H^{d-1}(K_k).
\]

Let $\mathcal R_\eps$ be the part of the $\eps$-neighborhood of $\partial P$ outside the cell prisms. The tangential margins have width $O(\eps)$, so $|\mathcal R_\eps|=O(\eps^2)$. The rescaled cells and the background convolution give $\|\nabla\widehat\phi_\eps\|_{L^\infty}\leq C_\delta\eps^{-1}$ and $\|D^2\widehat\phi_\eps\|_{L^\infty}\leq C_\delta\eps^{-2}.$ Hence $\int_{\mathcal R_\eps} e_\eps\,dx\leq C_\delta\eps^{-1}|\mathcal R_\eps|=O(\eps)$. Summing over the tiles and using $3\gamma\Per(P)\leq\delta/2$ gives
\begin{equation}\label{eq:polyenergy}
    \limsup_{\eps\to0}\left(\omega_p S_\eps(\widehat\phi_\eps)+\omega_a\int_\Omega b(Q,\nabla\widehat\phi_\eps)\dd\right)\leq \int_{\partial^*P}\tau(Q,\nu_P)\,d\mathcal H^{d-1}+\frac{\delta}{2}.
\end{equation}

Since $\widehat\phi_\eps=\chi_P$ outside an $O(\eps)$-thick boundary layer, the derivative bounds and $W'(0)=W'(1)=0$ give $D_\eps(\widehat\phi_\eps)\leq C_\delta\eps^{-2}$ and $\|\widehat\phi_\eps-\chi_P\|_{L^1}\leq C_\delta\eps$.

Choose nonnegative $\zeta_{\rm in}\in C_c^\infty(P^\circ)$ and $\zeta_{\rm out}\in C_c^\infty((P^c)^\circ)$, each of integral one. Set $m_\eps=v-\int_\Omega\widehat\phi_\eps\dd$ and $\phi_\eps=\widehat\phi_\eps+(m_\eps)_+\zeta_{\rm out}-(m_\eps)_-\zeta_{\rm in}$ with $(m)_\pm=\max\{\pm m,0\}$. Then $\int_\Omega\phi_\eps\dd=v$. For small $\eps$, $\widehat\phi_\eps$ equals the corresponding well on each support. Since $|m_\eps|=O(\eps)$, the correction preserves $0\leq\phi_\eps\leq1$ and $\phi_\eps\to\chi_P$ in $L^1$. On the support of the correction,
\[
    |\nabla\phi_\eps|+|D^2\phi_\eps|+|W'(\phi_\eps)|=O(\eps),\qquad W(\phi_\eps)=O(\eps^2).
\]
Thus the correction adds $O(\eps)$ to the mixing and anchoring energy and $O(\eps^{-1})$ to $D_\eps$. Consequently, $D_\eps(\phi_\eps)\leq C_\delta\eps^{-2}$ and $\beta D_\eps(\phi_\eps)\to0$ by \eqref{eq:scale}. The bulk energy converges for fixed $Q$ by the $L^1$ convergence of $\phi_\eps$, so \eqref{eq:polyenergy} gives the claim.
\end{proof}

\begin{proposition}[Density for the limit energy]\label{prop:density}
If $F_\lambda(Q,\chi_E)<\infty$, there are smooth periodic tensors $Q_m$ and polyhedral sets $P_m$ of volume $v$ such that
\[
    Q_m\to Q\text{ in }H^1,\qquad\chi_{P_m}\to\chi_E\text{ in }L^1(\Omega),\qquad F_\lambda(Q_m,\chi_{P_m})\to F_\lambda(Q,\chi_E).
\]
\end{proposition}

The proof is given in Appendix~\ref{app:density-proof}.

\begin{proof}[Proof of Theorem~\ref{thm:main}]
For a finite-energy target $(Q,\chi_E)$, take $(Q_m,P_m)$ from Proposition~\ref{prop:density}. Apply Proposition~\ref{prop:poly} with error $1/m$ to obtain $\phi_\eps^{(m)}$. Choose $\eps_m\downarrow0$ so that for $0<\eps\leq\eps_m$,
\[
    \|\phi_\eps^{(m)}-\chi_{P_m}\|_{L^1}\leq m^{-1},\qquad F_{\eps,\lambda}(Q_m,\phi_\eps^{(m)})\leq F_\lambda(Q_m,\chi_{P_m})+2m^{-1}.
\]
Use $(Q_m,\phi_\eps^{(m)})$ for $\eps_{m+1}<\eps\leq\eps_m$. Proposition~\ref{prop:density} and these estimates give convergence in $X$ and the recovery inequality. The upper inequality is automatic at infinite-energy targets. Together with Theorem~\ref{thm:lower}, this proves $\Gamma$-convergence.

Lemma~\ref{lem:compact} gives asymptotic equicoercivity, and Theorem~\ref{thm:existence} gives diffuse minimizers. The periodic slab $E=\{0<x_1<v/\Lbox^{d-1}\}$ with $Q=0$ has finite limit energy, so its recovery sequence bounds the diffuse minima. Every sequence of approximate minimizers therefore has a subsequence converging in $X$. The lower bound at its limit and the recovery inequality at each finite-energy competitor show that the limit minimizes $F_\lambda$ and give \eqref{eq:minimizerconclusion}.
\end{proof}

\section{Small-droplet limits and tactoid geometry}\label{sec:corner}

We first take $\lambda\to0$ in the sharp-interface energy \eqref{eq:limit} at fixed anchoring strength for droplets confined to a cube $U$. The limiting problem minimizes the surface energy over constant tensors and droplets of prescribed volume in $U$. In $\R^d$, the Wulff construction reduces the shape minimization to the choice of a constant tensor, whose spectrum determines the tip geometry at strong anchoring.

\subsection{Small-droplet limit \texorpdfstring{$(\lambda\to0)$}{(lambda to 0)} and Wulff reduction}
\label{sec:constant-tensor}\label{ri:sec:wulff}

Fix $d\in\{2,3\}$ and the parameters of Section~\ref{sec:dimensionalextension} other than $\lambda$, with $\omega_a>0$. We suppress the dimension index in \eqref{eq:falpha} and \eqref{eq:limit}. Choose an open cube $U\Subset(-\Lbox/2,\Lbox/2)^d$ containing a ball of volume $v$, and set
\begin{equation}\label{ri:eq:droplet-class}
    \mathcal D_v(U)=\left\{E\subset\R^d:
    |E\setminus U|=0,\quad |E|=v,\quad\Per(E;\R^d)<\infty\right\}.
\end{equation}
The Euclidean and periodic perimeters agree on $\mathcal D_v(U)$. For the sharp-interface energy \eqref{eq:limit}, define
\begin{equation}\label{eq:localized-minimum}
    m_\lambda=\inf_{\substack{Q\in H^1(\Omega;\Szero^d)\\ E\in\mathcal D_v(U)}}F_\lambda(Q,\chi_E).
\end{equation}

Let $M(Q)=Q+(s_+/d)I_d$ as in Proposition~\ref{prop:explicit-density}. By Young's inequality, $f_\alpha(Q,p)\geq2\sqrt{\alpha\omega_a}\,|M(Q)p|$. The right-hand side is convex in $p$, so the same bound holds for $h_\alpha$. Integrating in \eqref{eq:falpha} and using \eqref{eq:phase-weight}, $\int_0^1\sqrt{t(1-t)}\,dt=\pi/8$, and \eqref{eq:taubounds},
we obtain
\begin{equation}\label{eq:surface-tensor-control}
    \tau(Q,p)\geq\max\left\{\sigma|p|,\frac{\pi}{4}\sqrt{6\sigma\omega_a}\,|M(Q)p|\right\}.
\end{equation}

\begin{proposition}[Small-droplet limit]
\label{ri:prop:constant-reduction}
For every $\lambda>0$, the infimum in \eqref{eq:localized-minimum} is attained, and
\begin{equation}\label{ri:eq:regular-ct}
    \lim_{\lambda\to0}m_\lambda=\min_{\substack{Q\in\Szero^d\\E\in\mathcal D_v(U)}}\int_{\partial^*E}\tau(Q,\nu_E)\,d\mathcal H^{d-1}.
\end{equation}
If $\lambda_j\downarrow0$ and admissible pairs $(Q_j,E_j)$ satisfy
\begin{equation}\label{eq:ct-almost-minimizers}
    F_{\lambda_j}(Q_j,\chi_{E_j})-m_{\lambda_j}\to0,
\end{equation}
then, along a subsequence, $Q_j\to Q^*$ in $H^1(\Omega;\Szero^d)$ and $\chi_{E_j}\to\chi_{E^*}$ in $L^1(\Omega)$, where $Q^*$ is constant and $(Q^*,E^*)$ attains the minimum in \eqref{ri:eq:regular-ct}.
\end{proposition}

\begin{proof}
Let $B\subset U$ be a ball of volume $v$. Testing with $(0,B)$ gives
\[
    m_\lambda\leq \lambda vV_d(0)+\int_{\partial B}\tau(0,\nu_B)\,d\mathcal H^{d-1}.
\]
By the growth bound for $V_d$ in Lemma~\ref{lem:coercivity}, \eqref{eq:bulk}, and \eqref{eq:surface-tensor-control},
\begin{equation}\label{eq:sharp-coercivity}
    F_\lambda(Q,\chi_E)\geq \frac{c}{\lambda}\|\nabla Q\|_{L^2(\Omega)}^2+ c\lambda\|Q\|_{L^2(\Omega)}^2+ \sigma\Per(E)-C\lambda v.
\end{equation}
For fixed $\lambda>0$, Rellich and $BV$ compactness give a subsequence of any minimizing sequence converging in $L^2\times L^1$ to an admissible pair. Lower semicontinuity of $F_\lambda$ follows from Theorem~\ref{thm:main}, so this pair attains $m_\lambda$.

Now let $(Q_j,E_j)$ satisfy \eqref{eq:ct-almost-minimizers}. The ball comparison bounds their energies uniformly. Set $\overline Q_j=|\Omega|^{-1}\int_\Omega Q_j\,dx$. By \eqref{eq:sharp-coercivity} and Poincar\'e's inequality,
\begin{equation}\label{eq:constant-tensor-bounds}
    \|Q_j-\overline Q_j\|_{H^1(\Omega)}\leq C\|\nabla Q_j\|_{L^2(\Omega)}\leq C\sqrt{\lambda_j},\qquad\Per(E_j)\leq C.
\end{equation}
Let $\gamma_j$ be an eigenvalue of $M(\overline Q_j)$ of largest absolute value, with unit eigenvector $e_j$. Choose $\psi\in C_c^\infty((-\Lbox/2,\Lbox/2)^d)$ equal to one near $\overline U$, and set $\zeta_j(x)=\psi(x)(x\cdot e_j)$. Let $T_j$ be the metric projection onto $\overline B_{1+|\gamma_j|}(0)\subset\R^d$, and define $z_j=\zeta_j T_j(M(Q_j)e_j)$. Since $T_j$ is $1$-Lipschitz and fixes $M(\overline Q_j)e_j=\gamma_j e_j$, $|T_j(M(Q_j)e_j)-\gamma_j e_j|\leq |Q_j-\overline Q_j|$. The Sobolev chain rule gives $|\nabla(T_j(M(Q_j)e_j))|\leq|\nabla Q_j|$ a.e. Since $\zeta_j$ is uniformly bounded in $W^{1,\infty}(\Omega)$, the product rule and \eqref{eq:constant-tensor-bounds} yield
\[
    \|z_j-\gamma_j\zeta_j e_j\|_{H^1(\Omega)}\leq C\|Q_j-\overline Q_j\|_{H^1(\Omega)}\leq C\sqrt{\lambda_j}.
\]
On $U$ we have $\nabla\zeta_j=e_j$. Moreover, $T_j$ is radial and $M(Q_j)$ is symmetric, so $|\widetilde z_j\cdot\nu_{E_j}|\leq\|\zeta_j\|_\infty|M(\widetilde Q_j)\nu_{E_j}|$. Applying \eqref{eq:BVproduct} to the bounded $H^1$ field $z_j$ therefore yields
\[
    v|\gamma_j|\leq \left|\int_{E_j}\Div z_j\,dx\right|+C\sqrt{\lambda_j}\leq C\int_{\partial^*E_j}|M(\widetilde Q_j)\nu_{E_j}|\,d\mathcal H^{d-1}+C\sqrt{\lambda_j}\leq C,
\]
where the last inequality follows from \eqref{eq:surface-tensor-control}. Thus $\overline Q_j$ is bounded. By $BV$ compactness and \eqref{eq:constant-tensor-bounds}, a subsequence satisfies $Q_j\to Q^*$ in $H^1(\Omega;\Szero^d)$ and $\chi_{E_j}\to\chi_{E^*}$ in $L^1(\Omega)$, for some constant $Q^*\in\Szero^d$ and $E^*\in\mathcal D_v(U)$.

Fix $\alpha>0$ and a test field $\xi(x,Q)=\sum_{i=0}^N\theta_i(x)a_i(Q)$ defined in Lemma~\ref{lem:boundaryduality}. Since the coefficients $\theta_i$ are smooth and periodic and the maps $a_i$ are smooth with compact support, $\xi$ and $\nabla_x\xi$ are Lipschitz in $Q$, uniformly in $x$. Since $Q^*$ is constant, the Sobolev chain rule gives
\[
    \|\xi(\cdot,Q_j)-\xi(\cdot,Q^*)\|_{H^1(\Omega)}\leq C_\xi\bigl(\|Q_j-Q^*\|_{L^2(\Omega)}+\|\nabla Q_j\|_{L^2(\Omega)}\bigr)\to0.
\] 
Since $\chi_{E_j}\to\chi_{E^*}$ in $L^2$, we have
\[
    -\int_{E_j}\Div(\xi(x,Q_j))\,dx\to-\int_{E^*}\Div(\xi(x,Q^*))\,dx.
\]
Taking the supremum in \eqref{eq:boundarydual} gives
\[
    \int_{\partial^*E^*}h_\alpha(Q^*,\nu_{E^*})\,d\mathcal H^{d-1}\leq\liminf_{j\to\infty}\int_{\partial^*E_j}h_\alpha(\widetilde Q_j,\nu_{E_j})\,d\mathcal H^{d-1}.
\]
Apply this inequality with $\alpha=g(t)$ for $0<t<1$. By Fatou's lemma, \eqref{eq:falpha}, and the nonnegativity of the bulk energy,
\begin{equation}\label{eq:ct-surface-liminf}
    \int_{\partial^*E^*}\tau(Q^*,\nu_{E^*})\,d\mathcal H^{d-1}\leq\liminf_{j\to\infty}F_{\lambda_j}(Q_j,\chi_{E_j}).
\end{equation}

Conversely, for every constant $Q$ and every $E\in\mathcal D_v(U)$, \eqref{eq:bulk} gives
\[
    \B_\lambda^{(d)}(Q,E)=\lambda\bigl[vV_d(Q)+\omega_v(|\Omega|-v)|Q|^2\bigr]\to0.
\]
Let $m_0$ denote the infimum of the surface energy over these pairs. Testing $m_\lambda$ with each such pair yields $\limsup_{\lambda\to0}m_\lambda\leq m_0$. Along a sequence realizing $\liminf_{\lambda\to0}m_\lambda$, compactness and \eqref{eq:ct-surface-liminf} give
\[
    m_0\leq\int_{\partial^*E^*}\tau(Q^*,\nu_{E^*})\,d\mathcal H^{d-1}\leq\liminf_{\lambda\to0}m_\lambda\leq\limsup_{\lambda\to0}m_\lambda\leq m_0.
\]
This proves \eqref{ri:eq:regular-ct}. Applying \eqref{eq:ct-surface-liminf} to any convergent subsequence of almost minimizers gives the last assertion.
\end{proof}

\paragraph{Full-space Wulff reduction.}
We now minimize the limiting surface energy over droplets in $\R^d$. For $Q\in\Szero^d$, define the Wulff body
\begin{equation}\label{eq:wulff-body}
    \mathcal W_Q=\{x\in\R^d:x\cdot p\leq\tau(Q,p)\text{ for every }p\in\R^d\}.
\end{equation}

\begin{proposition}[Wulff reduction]\label{prop:wulff-reduction}
The full-space surface problem satisfies
\begin{equation}\label{ri:eq:constant-minimum}
    \min_{\substack{Q\in\Szero^d,\ E\subset\R^d\\|E|=v,\ \Per(E)<\infty}}\int_{\partial^*E}\tau(Q,\nu_E)\,d\mathcal H^{d-1}=\min_{Q\in\Szero^d}d|\mathcal W_Q|^{1/d}v^{(d-1)/d}.
\end{equation}
Both minima are attained. For each $Q\in\Szero^d$, set
\begin{equation}\label{ri:eq:wulff-equality}
    E_Q=\left(\frac{v}{|\mathcal W_Q|}\right)^{1/d}\mathcal W_Q.
\end{equation}
Up to null sets, the minimizing pairs are precisely $(Q^*,x_0+E_{Q^*})$, where $Q^*$ minimizes $|\mathcal W_Q|$ and $x_0\in\R^d$. The full-space and localized minima agree if and only if a translate of $E_{Q^*}$ belongs to $\mathcal D_v(U)$ for some minimizing tensor $Q^*$.
\end{proposition}

\begin{proof}
Fix $Q\in\Szero^d$. By \eqref{eq:falpha} and \eqref{eq:taubounds}, $\tau(Q,\cdot)$ is finite, convex, and positively one-homogeneous. Hence it is the support function of the body \eqref{eq:wulff-body} \cite[Theorem~1.7.1]{Schneider}, and
\[
    \tau(Q,p)=\max_{x\in\mathcal W_Q}x\cdot p,\qquad\overline B_\sigma(0)\subseteq\mathcal W_Q.
\]
The anisotropic isoperimetric theorem \cite[Theorem~1.1]{FMP} gives
\begin{equation}\label{ri:eq:wulff-minimum}
    \min_{\substack{E\subset\R^d,\ |E|=v\\\Per(E)<\infty}}\int_{\partial^*E}\tau(Q,\nu_E)\,d\mathcal H^{d-1}=d|\mathcal W_Q|^{1/d}v^{(d-1)/d}.
\end{equation}
At fixed $Q$, equality holds precisely for translates of $E_Q$ in \eqref{ri:eq:wulff-equality}, up to null sets.

Since $M(Q)$ is symmetric, \eqref{eq:surface-tensor-control} gives
\[
    \max_{|y|\leq1}\bigl(cM(Q)y\bigr)\cdot p=c|M(Q)p|\leq\tau(Q,p)\qquad\text{for every }p\in\R^d,
\]
with $c>0$ independent of $Q$. Hence $cM(Q)\overline B_1(0)\subseteq\mathcal W_Q$ by \eqref{eq:wulff-body}. Let $\gamma$ be an eigenvalue of $M(Q)$ of largest absolute value and $e$ a corresponding unit eigenvector. By convexity, the two cones joining $\overline B_\sigma(0)\cap e^\perp$ to $\pm c|\gamma|e$ lie in $\mathcal W_Q$. Their combined volume gives
\begin{equation}\label{ri:eq:constantcoercivity}
    |\mathcal W_Q|\geq\frac{2c}{d}|B_1^{d-1}|\sigma^{d-1}|\gamma|\geq c_1|Q|-C,
\end{equation}
since $|M(Q)|\leq\sqrt d\,|\gamma|$.

As $Q'\to Q$, continuity of $\tau$ gives uniform convergence of the support functions on $\mathbb S^{d-1}$. Since $\tau(Q,p)\geq\sigma|p|$, for each $0<\delta<1$ and all $Q'$ sufficiently close to $Q$,
\[
    (1-\delta)\mathcal W_Q\subseteq\mathcal W_{Q'}\subseteq(1+\delta)\mathcal W_Q.
\]
Thus $Q\mapsto|\mathcal W_Q|$ is continuous and coercive, so it attains its minimum. Equations \eqref{ri:eq:wulff-minimum} and \eqref{ri:eq:wulff-equality} identify all minimizing pairs.

The full-space minimum is at most the localized minimum. Equality holds if a full-space minimizing droplet belongs to $\mathcal D_v(U)$. Conversely, if the minima agree, any minimizing pair $(Q^*,E^*)$ in \eqref{ri:eq:regular-ct} also minimizes the full-space problem \eqref{ri:eq:constant-minimum}. By the equality case in \eqref{ri:eq:wulff-minimum}, $E^*=x_0+E_{Q^*}$ up to a null set for some $x_0\in\R^d$.
\end{proof}

\subsection{Strong anchoring \texorpdfstring{$(\omega_a\to+\infty)$}{(omega-a to infinity)} and tip geometry}
\label{sec:strong-anchoring}\label{sec:optimizing-tips}

Set $\eta=\omega_a s_+^2/\sigma$, with $\sigma$ given by \eqref{eq:phase-weight}. For each $\eta>0$, let $Q_\eta^*$ minimize $|\mathcal W_Q|$ in \eqref{ri:eq:constant-minimum}. We first compare $Q_\eta^*$ with the full-amplitude uniaxial tensor and then determine the axial opening angles and aspect ratios of the minimizing Wulff shapes in two and three dimensions.

Let $q_1,\ldots,q_d$ be the eigenvalues of $Q$, and let $b_d$ be given by \eqref{eq:dancho}. Denote by $c$ the minimum of $\omega_a b_d(Q,\cdot)/\sigma$ over the unit sphere and by $w$ its excess above this minimum in direction $\nu\in\mathbb S^{d-1}$. Thus
\begin{equation}\label{eq:normalized-anchoring}
    c(Q)=\frac{\omega_a}{\sigma}\min_{1\leq i\leq d}\left(q_i+\frac{s_+}{d}\right)^2,\qquad w(Q,\nu)=\frac{\omega_a}{\sigma}|M(Q)\nu|^2-c(Q).
\end{equation}
Fix $Q$ and $\nu$, write $c=c(Q)$ and $w=w(Q,\nu)$, and set $u(t)=c+g(t)/\sigma=c+6t(1-t)$. For $0<t<1$, the radial formula \eqref{eq:radial-relaxation} gives
\[
    \frac{h_{g(t)}(Q,\nu)}{\sigma}=\min_{r\geq1}\left(u(t)r+\frac{w}{r}\right)=2\sqrt{u(t)w}+\bigl(\sqrt{u(t)}-\sqrt w\bigr)_+^2.
\]
Integrating in \eqref{eq:falpha} yields
\begin{equation}\label{eq:spatial-width-function}
    \tau(Q,\nu)=\sigma H_c(w),\qquad H_c(w)=2\sqrt w\int_0^1\sqrt{u(t)}\,dt+\int_0^1\bigl(\sqrt{u(t)}-\sqrt w\bigr)_+^2\,dt,
\end{equation}
where $x_+=\max\{x,0\}$. For each $0<t<1$, the minimum of $u(t)r+w/r$ over $r\geq1$ is attained and is strictly increasing in each of $c$ and $w$. Integration in $t$ gives the same monotonicity for $H_c(w)$. At $w=0$, the minimum is attained at $r=1$, so $H_c(0)=\int_0^1 u(t)\,dt=1+c$. Since $\max_{[0,1]}u=c+3/2$,
\begin{equation}\label{eq:support-linear-branch}
    H_c(w)\geq2\sqrt w\int_0^1\sqrt{u(t)}\,dt,\qquad\text{with equality if and only if }w\geq c+\tfrac32.
\end{equation}

For a convex body $K$ and $x\in\partial K$, let
\[
    N_K(x)=\{p\in\R^d:p\cdot(y-x)\leq0\text{ for every }y\in K\}.
\]
Since $\tau(Q,\cdot)$ is the support function of $\mathcal W_Q$, the normal cone at any $x\in\partial\mathcal W_Q$ is given by
\begin{equation}\label{eq:wulff-normal-cone}
    N_{\mathcal W_Q}(x)=\{p\in\R^d : x\cdot p=\tau(Q,p)\}.
\end{equation}

\subsubsection{The uniaxial reference body and strong-anchoring selection}
For $n\in\mathbb S^{d-1}$, set $Q_{s_+}(n)=s_+(n\otimes n-I_d/d)$ and $\mathcal W_\eta=\mathcal W_{Q_{s_+}(n)}$. Since $M(Q_{s_+}(n))=s_+n\otimes n$, \eqref{eq:normalized-anchoring} gives $c=0$ and $w=\eta(\nu\cdot n)^2$. Hence
\begin{equation}\label{ri:eq:full-h}
    \tau(Q_{s_+}(n),\nu)=\sigma H_0\!\left(\eta(\nu\cdot n)^2\right),\qquad |\nu|=1.
\end{equation}

\begin{proposition}[Geometry of the full-amplitude Wulff body]
\label{ri:prop:tips}
Let $d\in\{2,3\}$, $n\in\mathbb S^{d-1}$, and $\eta>3/2$.
\begin{enumerate}
\item \emph{Half-widths and axial tips.}
The axial and transverse half-widths of $\mathcal W_\eta$ are
\begin{equation}\label{ri:eq:tips}
    a_\eta=\frac{\pi\sigma}{4}\sqrt{6\eta},\qquad b_\eta=\sigma.
\end{equation}
The axial endpoints $\pm a_\eta n$ are tips with normal cones
\begin{equation}\label{eq:reference-tip-normal-cones}
    N_{\mathcal W_\eta}(\pm a_\eta n)=\left\{p\in\R^d:\pm p\cdot n\geq\sqrt{\frac{3}{2\eta}}\,|p|\right\}.
\end{equation}
For $d=2$, let $\alpha_\eta$ denote the opening angle of $\mathcal W_\eta$ at either tip. For $d=3$, let $\alpha_\eta$ denote the corresponding angle in any planar section through the axis $\R n$. In both dimensions,
\begin{equation}\label{ri:eq:tip-ar}
    \alpha_\eta=2\arcsin\sqrt{\frac{3}{2\eta}},\qquad\frac{a_\eta}{b_\eta}=\frac{\pi}{4}\sqrt{6\eta}.
\end{equation}

\item \emph{Volume and fixed-volume droplets.}
As $\eta\to\infty$,
\begin{equation}\label{ri:eq:wulff-volume-bounds}
    |\mathcal W_\eta|\asymp\sigma^d\sqrt{\eta}.
\end{equation}
For $v>0$, set $r_{\eta,v}=(v/|\mathcal W_\eta|)^{1/d}$. The axial and transverse half-widths of the volume-$v$ droplet $E_{\eta,v}=r_{\eta,v}\mathcal W_\eta$ satisfy
\begin{equation}\label{ri:eq:physical-scales}
    \ell_\parallel=r_{\eta,v}a_\eta\asymp v^{1/d}\eta^{(d-1)/(2d)},\qquad\ell_\perp=r_{\eta,v}b_\eta\asymp v^{1/d}\eta^{-1/(2d)}.
\end{equation}
At $Q=Q_{s_+}(n)$, this droplet attains the minimum
\begin{equation}\label{eq:reference-minimum-scaling}
\begin{aligned}
    \min_{\substack{E\subset\R^d,\ |E|=v\\ \Per(E)<\infty}}\int_{\partial^*E}\tau(Q_{s_+}(n),\nu_E)\,d\mathcal H^{d-1}=d|\mathcal W_\eta|^{1/d}v^{(d-1)/d}\asymp \sigma v^{(d-1)/d}\eta^{1/(2d)}.
\end{aligned}
\end{equation}
The constants in these comparisons are independent of $\eta$ and $v$.
\end{enumerate}
\end{proposition}

\begin{proof}
Evaluating \eqref{ri:eq:full-h} along $n$ and along a unit vector perpendicular to $n$ gives $a_\eta=\sigma H_0(\eta)$ and $b_\eta=\sigma H_0(0)=\sigma$. Since $\eta>3/2$, equality in
\eqref{eq:support-linear-branch} gives
\[
    a_\eta=2\sigma\sqrt{\eta}\int_0^1\sqrt{6t(1-t)}\,dt=\frac{\pi\sigma}{4}\sqrt{6\eta}.
\]
Since $M(Q_{s_+}(n))=s_+n\otimes n$, \eqref{eq:surface-tensor-control} now yields $\tau(Q_{s_+}(n),p)\geq\max\{\sigma|p|,a_\eta|p\cdot n|\}$. Thus $\overline B_\sigma(0)\subseteq\mathcal W_\eta$ and $x_\pm=\pm a_\eta n\in\mathcal W_\eta$ by \eqref{eq:wulff-body}. For $p\ne0$, \eqref{ri:eq:full-h} and the equality condition in \eqref{eq:support-linear-branch} give
\[
    \tau(Q_{s_+}(n),p)=x_\pm\cdot p\quad\Longleftrightarrow\quad\pm p\cdot n\geq\sqrt{\frac{3}{2\eta}}\,|p|.
\]
Equation~\eqref{eq:wulff-normal-cone} gives \eqref{eq:reference-tip-normal-cones}. By axial symmetry, the normal sector in each axial section has half-angle $\arccos\sqrt{3/(2\eta)}$. Its polar cone therefore has opening angle $\pi-2\arccos\sqrt{3/(2\eta)}$, which gives \eqref{ri:eq:tip-ar} together with \eqref{ri:eq:tips}.

By convexity, the two cones joining $\overline B_\sigma(0)\cap n^\perp$ to $x_\pm$ lie in $\mathcal W_\eta$. Its half-widths place it inside the cylinder of half-length $a_\eta$ and radius $\sigma$. Hence
\[
    \frac{2}{d}|B_1^{d-1}|a_\eta\sigma^{d-1}\leq|\mathcal W_\eta|\leq 2|B_1^{d-1}|a_\eta\sigma^{d-1}.
\]
Substituting \eqref{ri:eq:tips} proves \eqref{ri:eq:wulff-volume-bounds}. It follows that $r_{\eta,v}\asymp v^{1/d}\sigma^{-1}\eta^{-1/(2d)}$. Multiplication by $a_\eta$ and $b_\eta$ gives \eqref{ri:eq:physical-scales}. Finally, \eqref{ri:eq:wulff-equality} identifies $E_{\eta,v}$ as a minimizer, and substitution of \eqref{ri:eq:wulff-volume-bounds} into \eqref{ri:eq:wulff-minimum} gives \eqref{eq:reference-minimum-scaling}.
\end{proof}

The Wulff shape in Proposition~\ref{ri:prop:tips} and the uniform-director Wulff shape of Prinsen and van der Schoot~\cite[Sec.~IV]{prinsen2003shape} both have two axial tips at sufficiently strong anchoring. For both shapes, the opening angle decreases as the inverse square root of the anchoring strength, and the aspect ratio grows as its square root. The relation between these two quantities depends on the surface tension. Writing $\alpha$ for the full opening angle, the surface tension prescribed by Prinsen and van der Schoot~\cite[Sec.~IV]{prinsen2003shape} gives $(R/r)\sin(\alpha/2)=2$, where $R/r$ is the aspect ratio. In our model, the surface tension is obtained by relaxing the energy density at each phase level $t$ and then integrating over $t$. The opening angle is determined by $\max_{t\in[0,1]}g(t)$, whereas the axial half-width depends on $\int_0^1\sqrt{g(t)}\,dt$. For $g(t)=6\sigma t(1-t)$, this gives $(a_\eta/b_\eta)\sin(\alpha_\eta/2)=3\pi/4$ by \eqref{ri:eq:tip-ar}. Thus, at the same opening angle, our Wulff shape has an aspect ratio larger by a factor of $3\pi/8$.

\begin{remark}
For a prescribed full-amplitude uniaxial tensor, the surface tension of Wu et al.~\cite{wu2025diffuse} and the iterated-limit surface tension of Shi et al.~\cite{shi2026analyzing} have the form
\[
    \tau(\nu)=a\sqrt{1+b(n\cdot\nu)^2}+c,\qquad |\nu|=1,
\]
with model-dependent constants $a>0$, $b\geq0$, and $c\geq0$. This is the support function of $\mathcal E\oplus c\overline B_1$ for an ellipsoid $\mathcal E$, so the axial endpoints are smooth, while in our new model the linear branch in \eqref{ri:eq:full-h} gives rise to axial tips for $\eta>3/2$. The normal cones at these tips are given by \eqref{eq:reference-tip-normal-cones}.
\end{remark}

The reference volume estimate \eqref{ri:eq:wulff-volume-bounds} bounds $|\mathcal W_{Q_\eta^*}|$ from above and allows us to control the eigenvalues of $M(Q_\eta^*)$ as $\eta\to\infty$.

\begin{proposition}[Strong-anchoring selection]\label{ri:prop:amplitude-strong}
Let $d\in\{2,3\}$ and let $Q_\eta^*$ minimize $|\mathcal W_Q|$ in \eqref{ri:eq:constant-minimum}, with $\omega_a=\eta\sigma/s_+^2$. For every $\eta>0$, $M(Q_\eta^*)$ is positive semidefinite. For all sufficiently large $\eta$, there is a unit vector $n_\eta$ such that
\begin{equation}\label{ri:eq:ct-rank-one-rate}
    |Q_\eta^*-Q_{s_+}(n_\eta)|\leq Cs_+\eta^{-1/2},
\end{equation}
where $C$ is independent of $\eta$ and $|\cdot|$ is the Frobenius norm. As $\eta\to\infty$,
\begin{equation}\label{ri:eq:ct-optimal}
    \frac{|\mathcal W_{Q_\eta^*}|}{|\mathcal W_{Q_{s_+}(n_\eta)}|}\to1.
\end{equation}
Define the axial rescaling by
\begin{equation}\label{ri:eq:spatial-axial-rescaling}
    A_\eta x=\eta^{-1/2}(x\cdot n_\eta)n_\eta+x-(x\cdot n_\eta)n_\eta.
\end{equation}
Then
\begin{equation}\label{ri:eq:spatial-wulff-shape-convergence}
    d_H\left(A_\eta\mathcal W_{Q_\eta^*},A_\eta\mathcal W_{Q_{s_+}(n_\eta)}\right)
    \to0,
\end{equation}
where $d_H$ is the Hausdorff distance.
\end{proposition}

\begin{proof}
We first show that $M(Q_\eta^*)$ is positive semidefinite. Let $\gamma_i$ be the eigenvalues of $M(Q_\eta^*)/s_+$, with corresponding orthonormal eigenvectors $e_i$. Since $Q_\eta^*$ is traceless, $\sum_i\gamma_i=1$. If some $\gamma_i<0$, then $S=\sum_i|\gamma_i|>1$. Define the comparison tensor
\[
    \widehat Q=s_+\left(\sum_{i=1}^d\frac{|\gamma_i|}{S}\,e_i\otimes e_i-\frac{I_d}{d}\right).
\]
Since $\sum_i|\gamma_i|/S=1$, we have $\widehat Q\in\Szero^d$. Since $M(\widehat Q)^2=S^{-2}M(Q_\eta^*)^2$, \eqref{eq:normalized-anchoring} gives $c(\widehat Q)=S^{-2}c(Q_\eta^*)$ and $w(\widehat Q,\nu)=S^{-2}w(Q_\eta^*,\nu)$ for every $\nu\in\mathbb{S}^{d-1}$. Hence
\[
    \tau(\widehat Q,\nu)=\sigma H_{c/S^2}(w/S^2)\leq \sigma H_c(w)=\tau(Q_\eta^*,\nu).
\]
The inequality is strict in any direction with $c+w>0$, in particular along an eigenvector with $\gamma_i\ne0$. Thus $\mathcal W_{\widehat Q}\subsetneq\mathcal W_{Q_\eta^*}$. Since both bodies have nonempty interior, $|\mathcal W_{\widehat Q}|<|\mathcal W_{Q_\eta^*}|$, contrary to the minimality of $Q_\eta^*$. Hence $\gamma_i\geq0$ for every $i$.

Order the eigenvalues as $\gamma_1\geq\cdots\geq\gamma_d\geq0$ and take $n_\eta=e_1$. Since $\sum_i\gamma_i=1$, we have $1/d\leq\gamma_1\leq1$. The identity $M(Q_{s_+}(n_\eta))=s_+n_\eta\otimes n_\eta$ gives
\begin{equation}\label{eq:tensor-spectral-distance}
    |Q_\eta^*-Q_{s_+}(n_\eta)|^2=s_+^2\left((\gamma_1-1)^2+\sum_{i=2}^d\gamma_i^2\right).
\end{equation}

Set $a_i=\max\{\sigma,(\pi\sigma/4)\sqrt{6\eta}\,|\gamma_i|\}$. By \eqref{eq:surface-tensor-control}, $\mathcal W_{Q_\eta^*}$ contains the convex hull of $\{\pm a_i e_i:1\leq i\leq d\}$. Its volume is $2^d\prod_i a_i/d!$, obtained by summing the simplex volumes in the $2^d$ orthants. Minimality and the reference volume bound \eqref{ri:eq:wulff-volume-bounds} give
\begin{equation}\label{ri:eq:rho-bound-proof}
    \frac{2^d}{d!}\prod_{i=1}^d a_i
    \leq |\mathcal W_{Q_\eta^*}|
    \leq |\mathcal W_{Q_{s_+}(n_\eta)}|
    \leq C\sigma^d\sqrt{\eta}.
\end{equation}
Since $\gamma_1\geq1/d$, we have $a_1\geq c\sigma\sqrt\eta$. Using $a_j\geq\sigma$ for $j\notin\{1,i\}$ in \eqref{ri:eq:rho-bound-proof} gives $a_i\leq C\sigma$ for $i\geq2$. Consequently,
\begin{equation}\label{eq:shifted-spectrum-rate}
    0\leq\gamma_i\leq C\eta^{-1/2}\quad(i\geq2),\qquad0\leq1-\gamma_1=\sum_{i=2}^d\gamma_i\leq C\eta^{-1/2}.
\end{equation}
Equation~\eqref{eq:tensor-spectral-distance} now gives \eqref{ri:eq:ct-rank-one-rate}.

Set $c_\eta=\gamma_1^2$. Since $\gamma_i\geq0$ and $\sum_i\gamma_i=1$, we have $c_\eta\leq1$. With $n_\eta=e_1$, the spectral decomposition gives
\[
    |M(Q_\eta^*)p|^2=s_+^2\sum_{i=1}^d\gamma_i^2(p\cdot e_i)^2\geq c_\eta s_+^2(p\cdot n_\eta)^2=c_\eta|M(Q_{s_+}(n_\eta))p|^2.
\]
Together with $g(t)|p|\geq c_\eta g(t)|p|$, this yields $f_{g(t)}(Q_\eta^*,p)\geq c_\eta f_{g(t)}(Q_{s_+}(n_\eta),p)$. Taking convex envelopes in $p$ and integrating in $t$ as in \eqref{eq:falpha}, we obtain the same inequality for the support functions. Hence
\begin{equation}\label{eq:strong-anchoring-inclusion}
    c_\eta\mathcal W_{Q_{s_+}(n_\eta)}\subseteq\mathcal W_{Q_\eta^*}.
\end{equation}
By minimality, the volume ratio in \eqref{ri:eq:ct-optimal} lies between $c_\eta^d$ and $1$. Since $c_\eta\to1$, the ratio tends to $1$.

For the shape comparison, write $K_\eta=A_\eta\mathcal W_{Q_\eta^*}$ and $H_\eta=A_\eta\mathcal W_{Q_{s_+}(n_\eta)}$. The double cone and cylinder for the reference body give $B_{c\sigma}(0)\subseteq H_\eta\subseteq B_{C\sigma}(0)$ uniformly for large $\eta$. By \eqref{eq:strong-anchoring-inclusion} and minimality, $c_\eta H_\eta\subseteq K_\eta$ and $c_\eta^d|H_\eta|\leq |K_\eta|\leq |H_\eta|$. Thus $K_\eta$ contains a ball of fixed positive radius and has bounded volume. It is also uniformly bounded. Indeed, for any $x\in K_\eta\setminus\{0\}$, the convex hull of $x$ and a central $(d-1)$-dimensional disk of fixed radius perpendicular to $x$ lies in $K_\eta$ and has volume proportional to $|x|$.

By Hausdorff compactness and continuity of volume \cite[Chapters~1--2]{Schneider}, along a subsequence of any sequence $\eta\to\infty$ we have $H_\eta\to H$ and $K_\eta\to K$. The preceding inclusions and inequalities give $H\subseteq K$ and $|H|=|K|$. Since $H$ has nonempty interior, a strict inclusion would imply $|H|<|K|$. Thus $H=K$, which proves \eqref{ri:eq:spatial-wulff-shape-convergence}.
\end{proof}

\begin{remark}\label{rem:box-fit}
By \eqref{ri:eq:wulff-volume-bounds} and \eqref{ri:eq:ct-optimal}, $|\mathcal W_{Q_\eta^*}|\asymp\sigma^d\sqrt\eta$. The inclusion \eqref{eq:strong-anchoring-inclusion} gives the lower diameter bound, and the boundedness of $A_\eta\mathcal W_{Q_\eta^*}$ gives the upper bound. Thus
\[
    \operatorname{diam}\mathcal W_{Q_\eta^*}\asymp\sigma\sqrt\eta,\qquad\operatorname{diam}E_{Q_\eta^*}\asymp v^{1/d}\eta^{(d-1)/(2d)}
\]
by the volume normalization \eqref{ri:eq:wulff-equality}. In particular, a translate of $E_{Q_\eta^*}$ fits in a cube of side length $\ell_U$ whenever
\begin{equation}\label{ri:eq:box-fit}
    \ell_U>Cv^{1/d}\eta^{(d-1)/(2d)}
\end{equation}
for sufficiently large $\eta$, with $C$ independent of $\eta$ and $v$. For fixed $U$ and $v$, every full-space minimizing droplet of volume $v$ has diameter greater than $\operatorname{diam}U$ for all sufficiently large $\eta$. Proposition~\ref{prop:wulff-reduction} then gives strict inequality between the localized and full-space minima.
\end{remark}

\subsubsection{Planar minimizers and axial tips}
A planar tensor has eigenvalues $q$ and $-q$ for some $q\geq0$. With $s_+$ fixed by the bulk potential in \eqref{eq:spatialbulk}, set $\rho=2q/s_+$. By rotational invariance, it suffices to minimize over
\begin{equation}\label{ri:eq:amplitude}
    Q_\rho=s_+\rho\left(e_1\otimes e_1-\frac12 I_2\right),\qquad \rho\geq0.
\end{equation}
The full-amplitude reference tensor corresponds to $\rho=1$. For $\nu\in\mathbb S^1$, write $\nu_1=\nu\cdot e_1$. Substituting \eqref{ri:eq:amplitude} into \eqref{eq:dancho} gives
\begin{equation}\label{ri:eq:amplitude-anchor}
    b_2(Q_\rho,\nu)=\frac{s_+^2}{4}(1-\rho)^2+s_+^2\rho\,\nu_1^2.
\end{equation}
The eigenvalues of $M(Q_\rho)/s_+$ are $(1+\rho)/2$ and $(1-\rho)/2$. By Proposition~\ref{ri:prop:amplitude-strong}, $M(Q_\rho)$ is positive semidefinite at every minimizing amplitude, so $(1-\rho)/2\geq0$. Hence the tensor minimization in \eqref{ri:eq:constant-minimum} reduces to
\begin{equation}\label{ri:eq:constant-rho-minimum}
    \min_{0\leq\rho\leq1}2\sqrt{v|\mathcal W_{Q_\rho}|}.
\end{equation}
For any minimizing amplitude $\rho_\eta$, \eqref{eq:shifted-spectrum-rate} gives
\begin{equation}\label{ri:eq:rho-rate}
    0\leq1-\rho_\eta\leq C\eta^{-1/2}.
\end{equation}

Comparing \eqref{ri:eq:amplitude-anchor} with \eqref{eq:normalized-anchoring}, we obtain $c=c(Q_\rho)=\eta(1-\rho)^2/4$ and $w(Q_\rho,\nu)=\eta\rho\nu_1^2$. Hence \eqref{eq:spatial-width-function} gives $\tau(Q_\rho,\nu)=\sigma H_c(\eta\rho\,\nu_1^2)$. Evaluating at $e_1$ and $e_2$ gives the axial and transverse half-widths $a_{\eta,\rho}$ and $b_{\eta,\rho}$, with
\begin{equation}\label{eq:planar-aspect-ratio}
    \frac{a_{\eta,\rho}}{b_{\eta,\rho}}=\frac{H_{c}(\eta\rho)}{1+c}.
\end{equation}
For $\rho=1$ and $\eta>3/2$, the ratio reduces to $(\pi/4)\sqrt{6\eta}$ by \eqref{ri:eq:tips}.

\begin{corollary}[Axial tips of planar minimizers]\label{ri:cor:optimized-corners}
For $\eta>0$ and $0<\rho\leq1$, equality in \eqref{eq:support-linear-branch} holds precisely when $\nu_1^2\geq k_{\eta,\rho}$, where
\begin{equation}\label{eq:planar-corner-threshold}
    k_{\eta,\rho}=\frac{c+3/2}{\eta\rho}=\frac{3}{2\eta\rho}+\frac{(1-\rho)^2}{4\rho}.
\end{equation}
If $k_{\eta,\rho}<1$, the Wulff body $\mathcal W_{Q_\rho}$ has two axial tips with opening angle
\begin{equation}\label{eq:planar-optimized-opening}
    \alpha_{\eta,\rho}=2\arcsin\sqrt{k_{\eta,\rho}}.
\end{equation}
For all sufficiently large $\eta$, this condition holds for every minimizing amplitude in \eqref{ri:eq:constant-rho-minimum}.
\end{corollary}

\begin{proof}
Substituting $w=\eta\rho\nu_1^2$ into \eqref{eq:support-linear-branch} gives the threshold \eqref{eq:planar-corner-threshold}. If $k_{\eta,\rho}<1$, equality holds at $\nu=e_1$, and hence
\[
    a_{\eta,\rho}=2\sigma\sqrt{\eta\rho}\int_0^1\sqrt{c+6t(1-t)}\,dt.
\]
Applying the same bound at $\nu=p/|p|$ and using one-homogeneity, we obtain, for $p\neq 0$,
\[
    \tau(Q_\rho,p)\geq a_{\eta,\rho}|p_1|,
\]
with equality precisely when $p_1^2\geq k_{\eta,\rho}|p|^2$. Thus $\pm a_{\eta,\rho}e_1\in\mathcal W_{Q_\rho}$, and \eqref{eq:wulff-normal-cone} gives
\[
    N_{\mathcal W_{Q_\rho}}(\pm a_{\eta,\rho}e_1)=\{p:\ \pm p_1\geq\sqrt{k_{\eta,\rho}}\,|p|\}.
\]
The normal sector has half-angle $\arccos\sqrt{k_{\eta,\rho}}$, which gives \eqref{eq:planar-optimized-opening} by polarity. For a minimizing amplitude, \eqref{ri:eq:rho-rate} gives $k_{\eta,\rho_\eta}=O(\eta^{-1})$, so the condition holds for all sufficiently large $\eta$.
\end{proof}

\subsubsection{Three-dimensional minimizers and opening angles in principal sections}
Up to rotation, any $Q\in\Szero^3$ can be written as
\begin{equation}\label{ri:eq:spatial-spectrum}
    Q=\operatorname{diag}(q_1,q_2,-q_1-q_2),\qquad (q_1,q_2)\in\R^2.
\end{equation}
For $d=3$, the tensor minimization in \eqref{ri:eq:constant-minimum} reduces, by rotational invariance and \eqref{ri:eq:spatial-spectrum}, to
\begin{equation}\label{ri:eq:spatial-spectral-minimum}
    \min_{(q_1,q_2)\in\R^2}3v^{2/3}
    \left|\mathcal W_{\operatorname{diag}(q_1,q_2,-q_1-q_2)}\right|^{1/3}.
\end{equation}
Choose an orthonormal eigenbasis $(e_i)_{i=1}^3$ of $M(Q)/s_+$, with eigenvalues ordered so that $|\gamma_1|\geq|\gamma_2|\geq|\gamma_3|$. These eigenvalues are a rearrangement of $1/3+q_i/s_+$, $i=1,2,3$, with $q_3=-q_1-q_2$. By \eqref{eq:normalized-anchoring},
\begin{equation}\label{eq:spatial-width-parameters}
    c=c(Q)=\eta\gamma_3^2,\qquad w_i:=w(Q,e_i)=\eta(\gamma_i^2-\gamma_3^2),\quad i=1,2,3.
\end{equation}
Thus $w_1\geq w_2\geq w_3=0$. For $p\in\mathbb S^2$, write $p_i=p\cdot e_i$. Then $w(Q,p)=w_1p_1^2+w_2p_2^2$, and \eqref{eq:spatial-width-function} gives
\begin{equation}\label{eq:spatial-support}
    \tau(Q,p)=\sigma H_c(w_1p_1^2+w_2p_2^2).
\end{equation}

\begin{theorem}[Biaxiality of three-dimensional minimizers]
\label{cor:spatial-biaxiality}
For all sufficiently large finite $\eta$, every minimizing tensor in \eqref{ri:eq:spatial-spectral-minimum} satisfies
\[
    \gamma_1>\gamma_2>\gamma_3\geq0.
\]
In particular, the tensor is biaxial and $w_2>0$.
\end{theorem}

\begin{proof}
Let $Q$ minimize $|\mathcal W_Q|$ and let $E=E_Q$ be given by \eqref{ri:eq:wulff-equality}. By Proposition~\ref{prop:wulff-reduction}, $(Q,E)$ minimizes the full-space surface energy in \eqref{ri:eq:constant-minimum}. Proposition~\ref{ri:prop:amplitude-strong} gives $\gamma_1\geq\gamma_2\geq\gamma_3\geq0$, and \eqref{eq:shifted-spectrum-rate} gives $\gamma_1>\gamma_2$ for all sufficiently large $\eta$. Suppose $\gamma_2=\gamma_3=a$. We construct a perturbation of $Q$ that lowers the surface energy with $E$ fixed.

For $p=\nu_E$ and $0<t<1$, \eqref{eq:radial-relaxation} reduces to minimizing $u(t)r+w_1p_1^2/r$ over $r\geq1$, since $w_2=0$. The minimizer is $r=r(t,p)=\max\{1,\sqrt{w_1p_1^2/u(t)}\}$. Using this $r$ in \eqref{eq:radial-relaxation} for $Q_\delta$ and subtracting the value at $Q$, we obtain from \eqref{eq:normalized-anchoring}
\begin{equation}\label{eq:spatial-density-variation}
    \frac{h_{g(t)}(Q_\delta,p)-h_{g(t)}(Q,p)}{\sigma}\leq \bigl(c(Q_\delta)-c(Q)\bigr)(r-r^{-1})+\frac{\omega_a}{\sigma r}\bigl(|M(Q_\delta)p|^2-|M(Q)p|^2\bigr).
\end{equation}
Since $r\leq 1+\sqrt{w_1/(6t(1-t))}$ and $\Per(E)<\infty$, an $O(\delta^2r)$ remainder integrates to $O(\delta^2)$ for fixed $\eta$.

If $a=0$, the shifted spectrum is $(1,0,0)$. For $0<\delta<1/3$, take $Q_\delta$ with shifted spectrum $(1-2\delta,\delta,\delta)$ in the same eigenbasis. Since $c(Q)=0$ and $c(Q_\delta)=\eta\delta^2$, \eqref{eq:spatial-density-variation} gives
\[
    h_{g(t)}(Q_\delta,p)-h_{g(t)}(Q,p)\leq -4\sigma\eta\delta\,\frac{p_1^2}{r}+4\sigma\eta\delta^2r.
\]
Since $p_1=\nu_E\cdot e_1$, the divergence theorem gives
\[
    \int_{\partial^*E}(x\cdot e_1)p_1\,d\mathcal H^2=\int_E\operatorname{div}\bigl((x\cdot e_1)e_1\bigr)\,dx=v>0.
\]
Thus $p_1\ne0$ on a set of positive boundary measure. Since $1\leq r(t,p)<\infty$ for $0<t<1$, the integral of $p_1^2/r$ over $(0,1)\times\partial^*E$ is positive. The negative first-order term therefore dominates the $O(\delta^2)$ remainder for small $\delta>0$.

If $a>0$, take $Q_\delta$ with shifted spectrum $(1-2a,a+\delta,a-\delta)$ in the same eigenbasis, with $0<\delta<a$. By \eqref{eq:spatial-width-parameters}, $c(Q_\delta)-c(Q)=\eta\bigl((a-\delta)^2-a^2\bigr)=-2\eta a\delta+\eta\delta^2$. Substituting the perturbed eigenvalues into \eqref{eq:spatial-density-variation} gives
\[
    h_{g(t)}(Q_\delta,p)-h_{g(t)}(Q,p)\leq 2\sigma\eta a\delta\left(-(r-r^{-1})+\frac{p_2^2-p_3^2}{r}\right)+\sigma\eta\delta^2r.
\]
Since $\gamma_2=\gamma_3$, interchanging $e_2$ and $e_3$ preserves both $E$ and $r(t,\cdot)$. Hence
\[
    \int_{\partial^*E}\frac{p_2^2-p_3^2}{r(t,p)}\,d\mathcal H^2=0\qquad (0<t<1).
\]
Since $r\geq1$, it suffices to find a boundary patch of positive area on which $r(t,\nu_E)>1$ for all sufficiently small $t>0$. By \eqref{eq:shifted-spectrum-rate}, $c=O(1)$ and $w_1/\eta\to1$. For all sufficiently large $\eta$, we may therefore choose a nonempty open patch
\[
    G\Subset\{p\in\mathbb S^2:c<w_1p_1^2<c+\tfrac32,\ p_1>0\}.
\]
For each $p\in G$, the equation $u(t)=w_1p_1^2$ has two simple roots that depend smoothly on $p$. The two branches of the relaxed integrand agree to first order at these roots. Differentiating the phase integral on the three resulting intervals gives $h:=\tau(Q,\cdot)|_{\mathbb S^2}\in C^2(G)$.

Where $u(t)<w_1p_1^2$, the normalized integrand is $2\sqrt{u(t)w_1}\,p_1$. Its spherical Hessian plus the integrand times $I$ vanishes, since $\nabla_{\mathbb S^2}^2p_1=-p_1I$. Where $u(t)>w_1p_1^2$, the integrand is $u(t)+w_1p_1^2$, and the corresponding matrix is $(u(t)-w_1p_1^2)I+2w_1\nabla_{\mathbb S^2}p_1\otimes\nabla_{\mathbb S^2}p_1>0$. Since $\max_{\overline G}w_1p_1^2<c+3/2=u(1/2)$, this second branch applies throughout $G$ on a fixed interval about $t=1/2$. Integration in $t$ therefore gives $\nabla_{\mathbb S^2}^2h+hI>0$ on $G$. The map $p\mapsto h(p)p+\nabla_{\mathbb S^2}h(p)$ has this matrix as its tangential derivative and locally parametrizes a patch of $\partial\mathcal W_Q$ of positive area. Dilation gives a patch of $\partial E$ with the same normals.

Finally, $\min_{\overline G}w_1p_1^2>c=u(0)$ implies that $r(t,p)>1$ throughout $G$ for all sufficiently small $t>0$. Hence
\[
    \int_0^1\int_{\partial^*E}\bigl(r(t,\nu_E)-r(t,\nu_E)^{-1}\bigr)\,d\mathcal H^2\,dt>0,
\]
so the perturbation lowers the surface energy for small $\delta>0$.

Both cases contradict the minimality of $(Q,E)$. Hence $\gamma_2>\gamma_3\geq0$, and \eqref{eq:spatial-width-parameters} gives $w_2>0$.
\end{proof}
We next determine how $w_2$ affects the opening angles in the two principal sections through the axis $\R e_1$.
\begin{corollary}[Principal half-widths and opening angles in principal sections]\label{cor:spatial-sectional-tips}
Let $R_i=\tau(Q,e_i)$ be the principal half-widths of $\mathcal W_Q$. Then $R_1\geq R_2\geq R_3$, and
\begin{equation}\label{eq:spatial-aspect-ratios}
    R_i=\sigma H_c(w_i),\qquad\frac{R_1}{R_2}=\frac{H_c(w_1)}{H_c(w_2)},\qquad\frac{R_1}{R_3}=\frac{H_c(w_1)}{1+c}.
\end{equation}
For $j=2,3$, consider the planar section $\mathcal W_Q\cap\operatorname{span}\{e_1,e_j\}$. Let $\alpha_{1j}$ denote the opening angle of its tangent cone at $R_1e_1$. By central symmetry, the angle at $-R_1e_1$ is the same. If $w_1\leq c+\tfrac32$, then $\alpha_{12}=\alpha_{13}=\pi$. If $w_1>c+\tfrac32$, set $k=(c+\tfrac32)/w_1$. Then
\begin{equation}\label{eq:spatial-sectional-angles}
    \alpha_{13}=2\arcsin\sqrt{k},\qquad\alpha_{12}=
    \begin{cases}
       2\arcsin\sqrt{k},&w_2=0,\\
       \pi,&w_2>0.
    \end{cases}
\end{equation}
\modify{In particular, for every minimizing tensor $Q_\eta^*$ and all sufficiently large $\eta$, the $e_1e_3$ section of $\mathcal W_{Q_\eta^*}$ has two axial tips. The corresponding opening angles satisfy
\begin{equation}\label{eq:spatial-opening-asymptotics}
    \alpha_{13}\sim\sqrt{\frac{6}{\eta}},\qquad \alpha_{12}=\pi\qquad\text{as }\eta\to\infty.
\end{equation}}
\end{corollary}

\begin{proof}
Evaluating \eqref{eq:spatial-support} at $p=e_i$ gives \eqref{eq:spatial-aspect-ratios}, and monotonicity of $H_c$ gives $R_1\geq R_2\geq R_3$. Reflection symmetry gives $R_i e_i\in\mathcal W_Q$. For each principal plane $P$, averaging a point of $\mathcal W_Q$ with its reflection across $P$ shows that its orthogonal projection also belongs to $\mathcal W_Q$. Thus the projection of $\mathcal W_Q$ onto $P$ equals $\mathcal W_Q\cap P$. For every $p\in P$, it follows that
\[
    \max_{x\in\mathcal W_Q\cap P} x\cdot p=\max_{x\in\mathcal W_Q} x\cdot p=\tau(Q,p).
\] 
For $P$ containing $e_1$, the normal cone of the section at $R_1e_1$ is therefore $N_{\mathcal W_Q}(R_1e_1)\cap P$.

Suppose first that $w_1\geq c+\tfrac32$. By \eqref{eq:spatial-aspect-ratios} and \eqref{eq:support-linear-branch},
\[
    R_1=\sigma H_c(w_1)=2\sigma\sqrt{w_1}\int_0^1\sqrt{u(t)}\,dt.
\]
By \eqref{eq:wulff-normal-cone}, every unit normal $p$ at $R_1e_1$ satisfies $R_1p_1=\tau(Q,p)\geq\sigma$, hence $p_1>0$. For every $p\in\mathbb S^2$ with $p_1>0$, we have
\[
    \tau(Q,p)\geq 2\sigma\sqrt{w(Q,p)}\int_0^1\sqrt{u(t)}\,dt\geq R_1p_1.
\]
Equality in the first inequality holds exactly when $w(Q,p)\geq c+\tfrac32$. Equality in the second holds exactly when $w_2p_2^2=0$, since $w(Q,p)=w_1p_1^2+w_2p_2^2$. It follows from \eqref{eq:wulff-normal-cone} that
\[
    N_{\mathcal W_Q}(R_1e_1)\cap\mathbb S^2=\left\{p\in\mathbb S^2: p_1\geq\sqrt{\frac{c+3/2}{w_1}},\quad w_2p_2^2=0\right\}.
\]
For $w_1>c+\tfrac32$, the normal sector in the $e_1e_3$ plane has half-angle $\arccos\sqrt{k}$. In the $e_1e_2$ plane it has the same half-angle if $w_2=0$ and reduces to the ray $\R_+e_1$ if $w_2>0$. Taking the polar cone in each plane gives \eqref{eq:spatial-sectional-angles}. If $w_1=c+\tfrac32$, both sectional normal cones reduce to $\R_+e_1$.

Suppose now that $w_1<c+\tfrac32$. On an interval about $t=1/2$, $u(t)>w_1\geq w(Q,p)$ for every $p\in\mathbb S^2$. On this interval the normalized integrand is $u(t)+w(Q,p)$, and for $p\ne e_1$,
\[
    u+w(Q,p)-(u+w_1)p_1=(1-p_1)(u-w_1p_1)+w_2p_2^2>0.
\]
At every other phase level, convexity and reflection symmetry give
\[
    h_{g(t)}(Q,p)\geq h_{g(t)}(Q,p_1e_1)=|p_1|h_{g(t)}(Q,e_1).
\]
Indeed, $p_1e_1$ is the midpoint of $(p_1,p_2,p_3)$ and $(p_1,-p_2,-p_3)$, at which $h_{g(t)}(Q,\cdot)$ takes the same value by symmetry. Integration in $t$ therefore gives $\tau(Q,p)>R_1p_1$ for every unit $p\ne e_1$. By \eqref{eq:wulff-normal-cone}, the only unit normal at $R_1e_1$ is $e_1$, so $\alpha_{12}=\alpha_{13}=\pi$.

For a minimizing tensor, \eqref{eq:shifted-spectrum-rate} and \eqref{eq:spatial-width-parameters} give $w_1/\eta\to1$, while Theorem~\ref{cor:spatial-biaxiality} gives $w_2>0$ for all sufficiently large $\eta$. Since the axial rescaling $A_\eta$ leaves the $e_3$-direction unchanged, the Hausdorff convergence in \eqref{ri:eq:spatial-wulff-shape-convergence} implies
\[
    R_3=\tau(Q_\eta^*,e_3)\to\sigma.
\]
By \eqref{eq:spatial-aspect-ratios}, $R_3=\sigma(1+c)$, and hence $c\to0$. Thus $w_1>c+\tfrac32$ for all sufficiently large $\eta$, and
\[
    k=\frac{c+3/2}{w_1}\sim\frac{3}{2\eta}.
\]
The conclusion \eqref{eq:spatial-opening-asymptotics} now follows from \eqref{eq:spatial-sectional-angles} and $\arcsin x\sim x$ as $x\to0$.
\end{proof}

\section{Numerical results}\label{sec:numerical}
\subsection{Numerical method}
For the Wulff shape computation, we minimize the constant-tensor problem \eqref{ri:eq:constant-minimum}. By rotational invariance, the optimization variable reduces to the scalar amplitude $\rho$ in \eqref{ri:eq:constant-rho-minimum} in 2D, and to two independent eigenvalues $(q_1,q_2)$ in \eqref{ri:eq:spatial-spectral-minimum} in 3D. In 2D, the support-function area formula gives
\begin{equation}\label{eq:WQ2}
    |\mathcal W_{Q_\rho}|=\frac12\int_0^{2\pi} \bigl(\tau_2^2-(\tau_2')^2\bigr)\,d\theta.
\end{equation}
In 3D, the corresponding support-function volume formula is
\begin{equation}\label{eq:WQ3}
    |\mathcal W_{\operatorname{diag}(q_1,q_2,-q_1-q_2)}|=\frac13\int_{\mathbb{S}^2}\tau_3\det\bigl(D^2_{\mathbb{S}^2}\tau_3+\tau_3 I_{T_\nu \mathbb{S}^2}\bigr)\,dw(\nu),
\end{equation}
where $D^2_{\mathbb{S}^2}$ and $I_{T_\nu \mathbb{S}^2}$ denote the covariant Hessian and the identity on the tangent plane to $\mathbb{S}^2$ at $\nu$. Although the resulting tactoids may exhibit two sharp tips, the relaxed density $h_\alpha^{(d)}$ in (4.8) is convex in $p$ and belongs to $C^{1,1}(\mathbb S^{d-1})$, and hence so does $\tau_d$. Thus, \eqref{eq:WQ2}--\eqref{eq:WQ3} remain exact, with the determinant in \eqref{eq:WQ3} vanishing on the corresponding tip normal cones.

We compute the effective surface tension $\tau_d(Q,p)$ from \eqref{eq:falpha} using the explicit formula of $h_\alpha^{(2)}$ in \eqref{eq:explicit-density}; specifically, we evaluate $\tau_2\bigl(\rho s_+(e_x\otimes e_x - I_2/2), (\cos\theta,\sin\theta)\bigr)$ in 2D and $\tau_3\bigl(\operatorname{diag}(q_1,q_2,-q_1-q_2), \nu\bigr)$ in 3D.
In 2D, 
we compute $\tau_2'$ by differentiating \eqref{eq:explicit-density} analytically with respect to $\theta$ under the integral sign,
and discretize the phase integral over $t\in[0,1]$ for both $\tau_2$ and $\tau_2'$ using 500-node Gauss--Legendre quadrature. Exploiting quadrant symmetry, the angular integral for $|\mathcal W_{Q_\rho}|$ in \eqref{eq:WQ2} is evaluated via the composite trapezoidal rule on a uniform grid of 2001 points over $\theta\in[0,\pi/2]$.
In 3D, by splitting the phase interval $t\in[0,1]$ at the branch-transition levels of \eqref{eq:explicit-density} (where the piecewise definition switches), the integral $\tau_3(\operatorname{diag}(q_1,q_2,-q_1-q_2),\nu)=\int_0^1 h_{g(t)}^{(3)}(\operatorname{diag}(q_1,q_2,-q_1-q_2),\nu)\,dt$ is evaluated analytically in closed form (in terms of elementary functions). Differentiating this closed-form expression analytically yields explicit formulas for both $\nabla_\nu\tau_3$ and the tangential curvature matrix $D^2_{\mathbb{S}^2}\tau_3 + \tau_3 I_{T_\nu\mathbb{S}^2}$ in a local orthonormal frame of $T_\nu\mathbb{S}^2$. Exploiting octant symmetry, the spherical integral in \eqref{eq:WQ3} is computed over the azimuthal angle $\varphi\in[0,\pi/2]$ and the polar variable $u=\cos\theta\in[0,1]$ by splitting $u\in[0,1]$ into subintervals at the branch-transition levels and applying product Gauss--Legendre quadrature with $80\times 80$ in $\varphi\times u$ on each subinterval.
The resulting 2D and 3D constant-tensor minimization problems are solved using Brent's method~\cite{Brent1973} and the Nelder--Mead method~\cite{NelderMead1965}, respectively. Finally, to enforce mass conservation with $v=\pi$ in 2D and $v=4\pi/3$ in 3D, each optimal Wulff body is rescaled by $(v/|\mathcal W_{Q_\rho}|)^{1/2}$ in 2D or $(v/|\mathcal W_{\operatorname{diag}(q_1,q_2,-q_1-q_2)}|)^{1/3}$ in 3D.

For the diffuse-interface computation, we minimize the free energy $F_{\eps,\lambda,\beta;\omega_a}^{(d)}$ in \eqref{eq:fixedenergy} subject to the mass constraint $\int_\Omega \phi\,dx = v$ ($v=\pi$ in 2D, $v=4\pi/3$ in 3D) and the box constraint $0 \le \phi \le 1$.
For numerical regularity, we replace the anchoring density $b_d$ in \eqref{eq:dancho} by
\begin{equation*}
    b_{d,\delta_{\rm a}}(Q_d,p) = \frac{\bigl|\bigl(Q_d+\frac{s_+}{d}I_d\bigr)p\bigr|^2}{\sqrt{|p|^2+\delta_{\rm a}^2}},
\end{equation*}
with $\delta_{\rm a}=0.02$.
The energy is discretized by the finite-difference method on a uniform periodic Cartesian grid with mesh size $h = 6/512$ on $[-3,3]^2$ in 2D and $h = 8/128$ on $[-4,4]^3$ in 3D. To avoid checkerboard oscillations while preserving discrete symmetry, the elastic and mixing gradient terms are discretized by one-sided finite differences (averaged over forward and backward stencils in 2D, and edge-centered forward stencils in 3D), while $\nabla\phi$ in the anchoring term is discretized by averaged one-sided differences in 2D and central differences in 3D.
To enforce the mass constraint, we employ an augmented Lagrangian method~\cite{NocedalWright2006}, minimizing at each outer iteration the penalized objective
\begin{equation*}
    \mathcal{L}_\mu(\phi,Q_d;\Lambda) = F_{\eps,\lambda,\beta;\omega_a}^{(d)}(Q_d,\phi) + \Lambda\left(\int_\Omega \phi\,dx - v\right) + \frac{\mu}{2}\left(\int_\Omega \phi\,dx - v\right)^2,
\end{equation*}
where $\Lambda$ is the Lagrange multiplier and the penalty parameter is set to $\mu=50$ in 2D and $\mu=30$ in 3D. Each subproblem is solved by the box-constrained L-BFGS-B algorithm~\cite{ZhuByrdLuNocedal1997} (enforcing $0\le\phi\le 1$); to improve conditioning and accelerate convergence, we apply diagonal scaling to $\phi$ and FFT-based spectral preconditioning to $Q$.

\subsection{Diffuse solutions and Wulff shapes}

To validate our analytical predictions, we compare three levels of description in both 2D and 3D: (i) full diffuse-interface minimizers $(Q,\phi)$ of $F_{\eps,\lambda,\beta;\omega_a}^{(d)}$ in \eqref{eq:fixedenergy}; (ii) optimized-amplitude Wulff shapes \eqref{ri:eq:constant-minimum}, obtained in the sharp-interface and small-droplet limits at finite anchoring strength; and (iii) full-amplitude uniaxial Wulff reference shapes, obtained by further taking the strong-anchoring limit \eqref{ri:eq:tip-ar}--\eqref{ri:eq:physical-scales}. Unless otherwise stated, the diffuse-interface simulations use $\beta = 0$, $\lambda = 10^{-3}$, $\omega_v = L_{\mathrm{void}} = 1$, $L = 2$, $\omega_p = 3$, and $\delta_a = 0.02$, with $(\ell_{\mathrm{box}}, v, \eps) = (6, \pi, 0.025)$ in 2D and $(8, 4\pi/3, 0.06)$ in 3D. In three dimensions we take $A/C=-1/3$ and $B/C=1$ in
\eqref{eq:spatialbulk}, which gives the equilibrium scalar
order parameter $s_+=\frac{B+\sqrt{B^2-24AC}}{4C}=1$ and fixes
$s_+ = B/C = 1$ in the planar potential \eqref{eq:planarbulk}.

\begin{figure}[H]
\centering
\includegraphics[width=\textwidth]{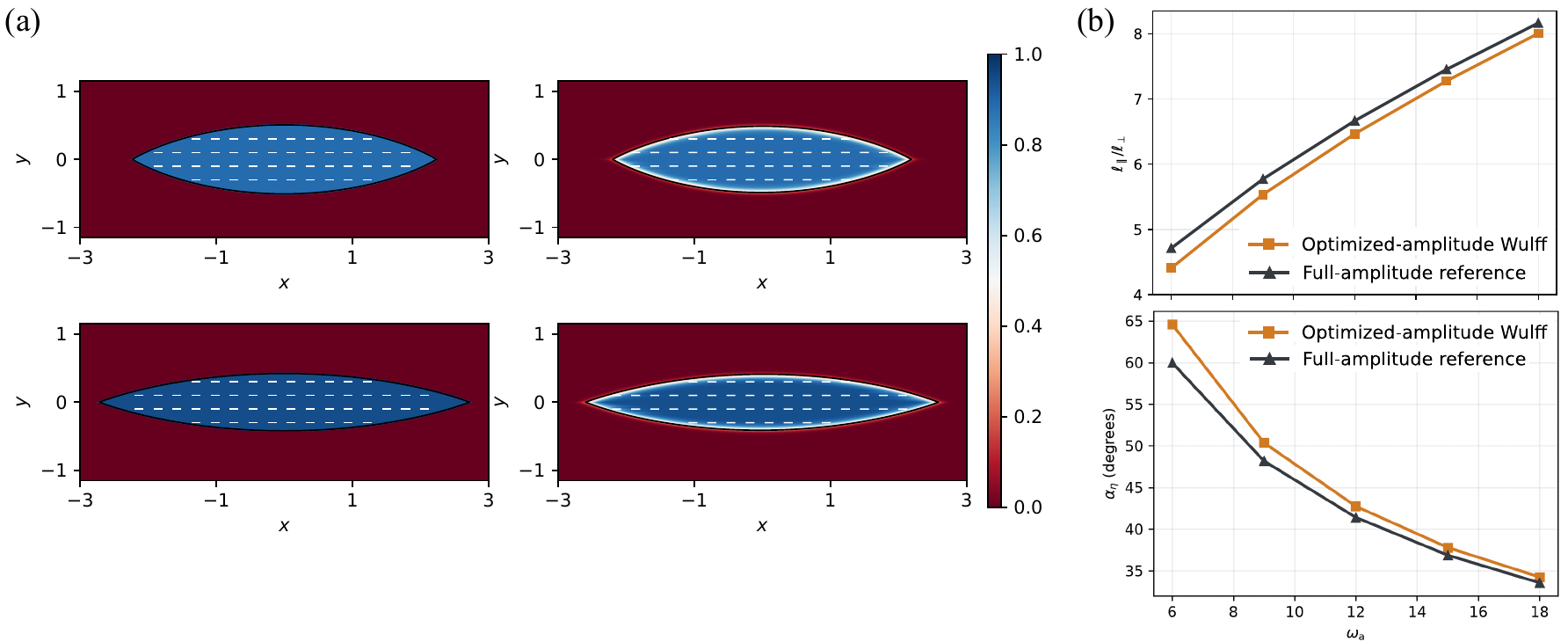}
\caption{(a) 2D tactoid configurations at $\omega_a = 6$ (top) and $\omega_a = 12$ (bottom): optimized-amplitude Wulff shapes (left) and computed diffuse-interface solutions (right). Colors (red--white--blue) represent $\sqrt{2\tr(Q_2^2)}\,\phi^2/s_+$, with $\phi = \chi_{\Wulff_{Q_\rho}}$ on the left. Black contours mark the Wulff boundary (left) and the $\phi = 1/2$ level set (right); white segments indicate the nematic director ($e_x$ (left), eigenvector of the largest eigenvalue of $Q_2$ (right)) for $\phi > 1/2$. The horizontal range $[-3,3]$ spans the full box, while the transverse view is cropped. (b) Aspect ratio $\ell_{\parallel}/\ell_{\perp}$ and opening angle $\alpha_\eta$ of the optimized planar Wulff shape versus the full-amplitude reference as functions of $\omega_a$.}
\label{fig:2D}
\end{figure}
\begin{figure}[H]
\centering
\includegraphics[width=\textwidth]{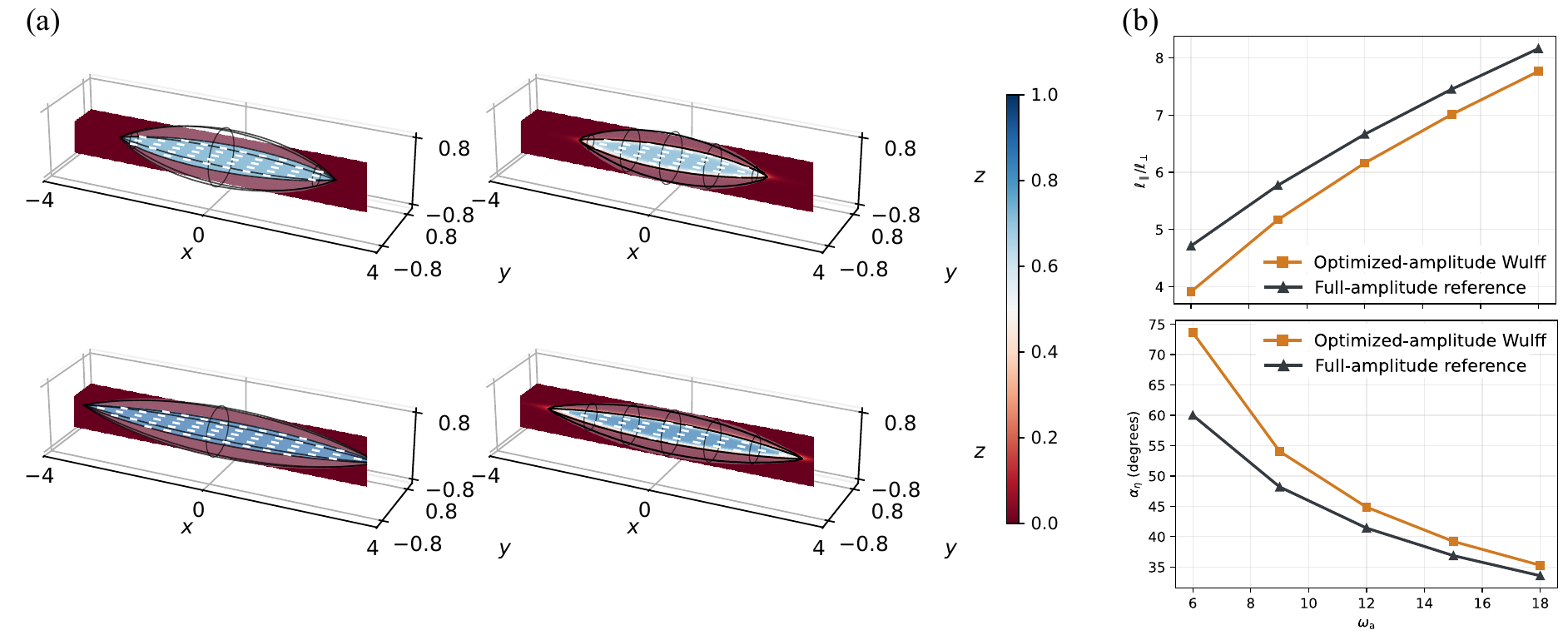}
\caption{(a) 3D tactoid configurations at $\omega_a = 6$ (top) and $\omega_a = 12$ (bottom): optimized-amplitude Wulff shapes (left) and computed diffuse-interface solutions (right). Colors (red--white--blue) represent $\sqrt{3/2\,\tr(Q_3^2)}\,\phi^2/s_+$, with $\phi = \chi_{\Wulff_{\operatorname{diag}(q_1,q_2,-q_1-q_2)}}$ on the left. Translucent surfaces mark the Wulff boundary (left) and the $\phi = 1/2$ level surface (right), with black curves showing meridional and transverse sections; white segments indicate the nematic director ($e_x$ (left), eigenvector of the largest eigenvalue of $Q_3$ (right)) for $\phi > 1/2$. The horizontal range $[-4,4]$ spans the full box, while the transverse view is cropped. (b) Mean aspect ratio $\ell_{\parallel}/\ell_{\perp}$ and sectional opening angle $\alpha_\eta$ of the optimized 3D Wulff shape versus the full-amplitude reference as functions of $\omega_a$.}
\label{fig:3D}
\end{figure}

Figs.~\ref{fig:2D}(a) and~\ref{fig:3D}(a) compare the optimized-amplitude Wulff shapes with the computed diffuse-interface solutions at $\omega_a=6$ and $12$. Both models produce elongated tactoid configurations with nearly uniform director alignment and two pointed ends. In particular, the $\phi=1/2$ level set of the diffuse solution closely matches the boundary of the optimized-amplitude Wulff shape in both 2D and 3D, in qualitative agreement with the predictions of the sharp-interface and small-droplet analysis.

Figs.~\ref{fig:2D}(b) and \ref{fig:3D}(b) provide a quantitative comparison between the optimized-amplitude Wulff shapes and the full-amplitude reference shapes across a range of anchoring strengths $\omega_a$, focusing on the aspect ratio and sectional opening angle. Specifically, we plot $\ell_{\parallel}/\ell_{\perp} = a_{\eta,\rho_\eta}/b_{\eta,\rho_\eta}$ and $\alpha_\eta = \alpha_{\eta,\rho_\eta}$ from \eqref{eq:planar-aspect-ratio}--\eqref{eq:planar-optimized-opening} in 2D, and the mean aspect ratio $\ell_{\parallel}/\ell_{\perp}=(R_1/R_2+R_1/R_3)/2$ and $e_1e_3$-sectional opening angle $\alpha_\eta = \alpha_{13}$ from \eqref{eq:spatial-aspect-ratios}--\eqref{eq:spatial-sectional-angles} in 3D, alongside the full-amplitude reference values from \eqref{ri:eq:tip-ar}. In both dimensions, increasing $\omega_a$ elongates the tactoid, leading to a larger aspect ratio and a smaller opening angle. Moreover, as $\omega_a$ grows, the optimized order amplitude approaches full saturation, and the discrepancy between the optimized-amplitude Wulff shape and the full-amplitude reference progressively vanishes.

\begin{figure}[H]
\centering
\includegraphics[width=0.38\textwidth]{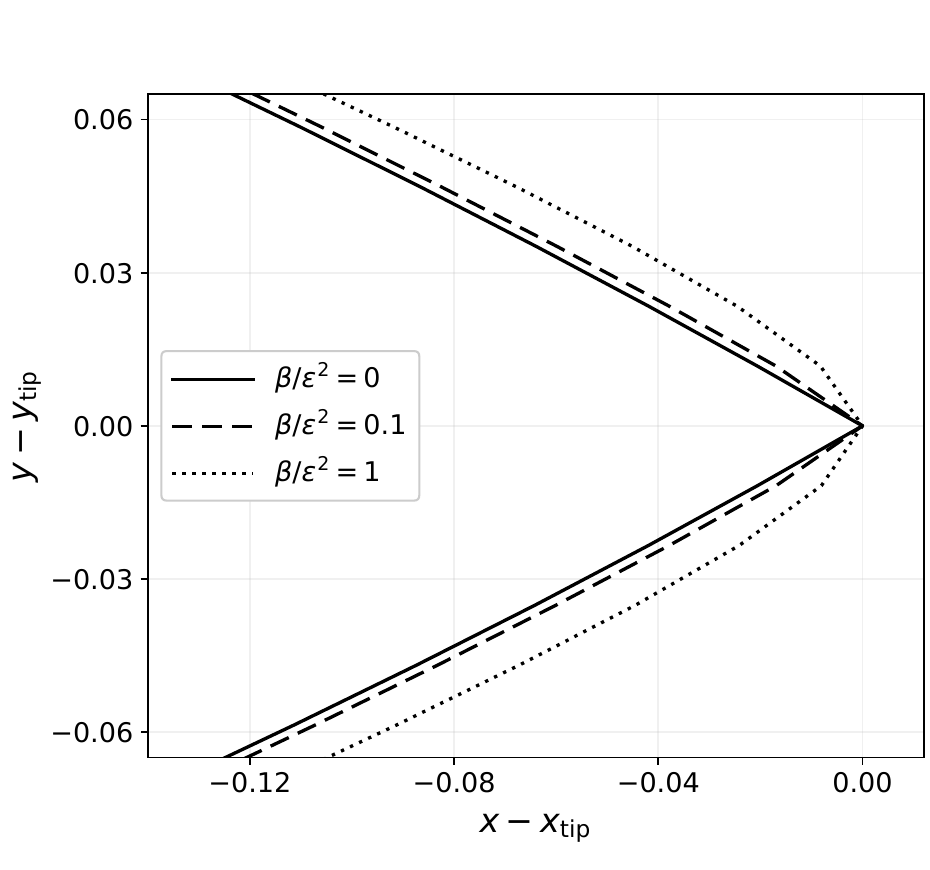}
\caption{Close-up of the $\phi = 1/2$ contours near the right tip of the 2D diffuse solution at $\omega_a = 6$, shifted to $(x-x_\beta^{\mathrm{tip}}, y-y_\beta^{\mathrm{tip}})$ so that each tip lies at the origin. Solid, dashed, and dotted curves correspond to $\beta/\eps^2 = 0$, $0.1$, and $1$, respectively.}
\label{fig:beta}
\end{figure}

Fig.~\ref{fig:beta} illustrates the effect of the Willmore term on the tip geometry of the diffuse-interface solution, taking the 2D case at $\omega_a = 6$ as an example. As $\beta/\eps^2$ increases from $0$ to $0.1$ and $1$, the tactoid tips remain pointed, while their opening angle visibly widens.

\section{Conclusions and discussion}

We derived a sharp-interface energy for nematic droplets with
nonconvex anchoring in a diffuse-interface Landau--de Gennes model.
At fixed interface thickness, the diffuse Willmore term provides
the compactness needed for the existence of minimizers. When
$\beta=o(\varepsilon^2)$, the energies jointly
$\Gamma$-converge in the order tensor and the phase field. The
effective surface tension is obtained by convexifying the combined
mixing and anchoring density in the phase gradient at each phase
value and integrating across the transition.

The subsequent small-droplet limit reduces the localized
droplet problem to surface-energy minimization over constant
tensors and droplet shapes. In the full-space Wulff problem, the
minimizing tensors approach the full-amplitude uniaxial family
as the anchoring strength increases. For sufficiently strong
finite anchoring, every planar minimizing Wulff shape has two axial tips. In three dimensions, the minimizing tensors are biaxial in this
regime. The principal section of each Wulff body spanned by the longest and shortest axes has two axial tips. In the other axial principal section, the opening angle at each axial endpoint is $\pi$.

Since the small-droplet limit $\lambda \to 0$ restricts the order tensor $Q$ to be spatially constant in our analysis, a natural next step is to relax this assumption to finite $\lambda > 0$, where $Q$ can vary spatially near the tips and bipolar tactoids may become energetically favorable; this raises the question of whether sharp tips persist and how the equilibrium droplet shape evolves. In this finite-$\lambda$ regime, mapping out the phase diagram of the diffuse-interface model and characterizing the bifurcations and transition pathways among distinct droplet morphologies as the anchoring strength, elastic parameter, and droplet volume vary would also be of considerable interest. More broadly, the diffuse-interface Landau--de Gennes framework can be extended to other liquid crystal systems. For instance, experiments on amyloid fibril suspensions show that cholesteric tactoids emerge as the droplet volume increases~\cite{bagnani2019amyloid}; incorporating a chiral elastic term would enable the model to investigate how the preferred twist competes with geometric confinement and interfacial anchoring as the droplet grows.
\section*{Acknowledgment}
Y.H. was supported by the National Natural Science Foundation of China (Grant No. 12601832), the Young Elite Scientists Sponsorship Program by the Beijing Association for Science and Technology, and the Young Faculty Development Fund of the School of Mathematics at Renmin University of China.
\appendix
\section{Explicit formula for the relaxed density}\label{app:explicit-density}

\begin{proof}[Proof of Proposition~\ref{prop:explicit-density}]
Fix $Q\in\Szero^d$ and $\alpha>0$. We claim that
\begin{equation}\label{eq:radial-relaxation}
    h_\alpha^{(d)}(Q,p)=\inf_{\substack{r>0\\r\geq|p|}}\Bigg(\bigl(\alpha+\omega_a\mu(Q)\bigr)r+\frac{\omega_a}{r}\bigl(|M(Q)p|^2-\mu(Q)|p|^2\bigr)\Bigg).
\end{equation}
Let $G(p)$ denote the right-hand side of \eqref{eq:radial-relaxation}. Since $M(Q)^2-\mu(Q)I_d$ is positive semidefinite, the quadratic form $p\mapsto |M(Q)p|^2-\mu(Q)|p|^2$ is convex. Its perspective $(|M(Q)p|^2-\mu(Q)|p|^2)/r$ is therefore jointly convex in $(p,r)$ for $r>0$. For $r_i>0$ with $r_i\geq |p_i|$, $i=0,1$, we have
\[
    |(1-\theta)p_0+\theta p_1|\leq (1-\theta)r_0+\theta r_1,\qquad 0<\theta<1.
\]
Joint convexity followed by taking the infimum over $r_0,r_1$ gives
\[
    G((1-\theta)p_0+\theta p_1)\leq (1-\theta)G(p_0)+\theta G(p_1).
\]
Thus $G$ is finite and convex on $\R^d$, hence continuous. Taking $r=|p|$ for $p\ne0$ gives $G(p)\leq f_\alpha(Q,p)$, and letting $r\downarrow0$ gives $G(0)=0$. Since $h_\alpha^{(d)}(Q,\cdot)=f_\alpha(Q,\cdot)^{**}$ by \eqref{eq:falpha}, we conclude that $G(p)\leq h_\alpha^{(d)}(Q,p)$.

Conversely, fix $p\ne0$ and $r>|p|$. Choose a unit eigenvector $e$ satisfying $M(Q)^2e=\mu(Q)e$. The line $p+\R e$ intersects the sphere of radius $r$ at two points $p_+,p_-$ such that $|p_+|=|p_-|=r$ and $p=\theta p_++(1-\theta)p_-$ for some $0<\theta<1$. The eigenvector relation gives
\[
    |M(Q)p_\pm|^2-\mu(Q)r^2=|M(Q)p|^2-\mu(Q)|p|^2.
\]
By convexity and the minorant property,
\begin{align*}
    h_\alpha^{(d)}(Q,p)&\leq\theta h_\alpha^{(d)}(Q,p_+)+(1-\theta)h_\alpha^{(d)}(Q,p_-)\\
    &\leq\bigl(\alpha+\omega_a\mu(Q)\bigr)r+\frac{\omega_a}{r}\bigl(|M(Q)p|^2-\mu(Q)|p|^2\bigr).
\end{align*}
For $p\ne0$, continuity in $r$ extends the preceding bound to $r=|p|$. Taking the infimum over $r\geq|p|$ gives $h_\alpha^{(d)}(Q,p)\leq G(p)$. At $p=0$, both sides vanish. Together with the reverse inequality, this proves \eqref{eq:radial-relaxation}.

For $|\nu|=1$, the minimum is attained at
\[
    r=\max\left\{1,\,\sqrt{\frac{\omega_a\bigl(|M(Q)\nu|^2-\mu(Q)\bigr)}{\alpha+\omega_a\mu(Q)}}\right\}.
\]
Substitution gives \eqref{eq:explicit-density}.
\end{proof}

\section{Auxiliary proofs for the recovery sequence}
\label{app:recovery-proofs}

We use the notation of Section~\ref{sec:sharp} and suppress the dimension index.

\subsection{Gradient oscillations}
\label{app:laminate-proof}

\begin{proof}[Proof of Lemma~\ref{lem:laminate}]
Fix $Q$ and set $Y=(0,1)^d$. By scalar relaxation \cite[Theorem~3.28(i)]{Dacorogna2004},
\[
    \inf_{\varphi\in W^{1,2}_0(Y)}\int_Y C_Q(p+\nabla\varphi)\,dy=\inf_{\varphi\in W^{1,2}_0(Y)}\int_Y C_Q^{**}(p+\nabla\varphi)\,dy= C_Q^{**}(p).
\]
The last equality follows from Jensen's inequality, $\int_Y\nabla\varphi\,dy=0$, and the choice $\varphi=0$. By \eqref{eq:CR} and \eqref{eq:anchoringpointwise}, the first integral is continuous under strong $W^{1,2}$ convergence. Its infimum over $C_c^\infty(Y)$ is therefore also $C_Q^{**}(p)$.

Fix $\gamma>0$. By continuity in $p$ and compactness of $\nabla U(\overline O)$, there exist $\varphi_1,\ldots,\varphi_N\in C_c^\infty(Y)$ such that
\[
    \min_{1\leq j\leq N}\int_Y C_Q(p+\nabla\varphi_j)\,dy\leq C_Q^{**}(p)+\gamma\qquad\text{for all }p\in\nabla U(\overline O).
\]
Take the cubes $K=x_K+hY$ of a regular grid with $\overline K\subset O$. For each $K$, fix $y_K\in K$, set $p_K=\nabla U(y_K)$, and choose an index $j$ attaining the minimum above at $p_K$. Define $\psi_K(y)=h\,\varphi_j((y-x_K)/h)$. Then $\psi_K\in C_c^\infty(K)$, and a change of variables gives
\begin{equation}\label{eq:mixturerecovery}
    \int_K C_Q(p_K+\nabla\psi_K)\,dy= |K|\int_Y C_Q(p_K+\nabla\varphi_j)\,dy\leq |K|\bigl(C_Q^{**}(p_K)+\gamma\bigr).
\end{equation}

The gradients $\nabla\psi_K$ are uniformly bounded by $\max_j\|\nabla\varphi_j\|_\infty$. Hence, for sufficiently small $h$, uniform continuity of $\nabla U$, $C_Q$, and $C_Q^{**}$ on the relevant compact sets gives, on each $K$,
\[
    |C_Q(\nabla U+\nabla\psi_K)-C_Q(p_K+\nabla\psi_K)|+|C_Q^{**}(\nabla U)-C_Q^{**}(p_K)|\leq\gamma.
\]
Extend each $\psi_K$ by zero and set $\psi=\sum_K\psi_K$ and $R_h=O\setminus\bigcup_K K$. Combining \eqref{eq:mixturerecovery} with the preceding estimate and summing over the cubes, we obtain
\[
    \int_O \bigl(C_Q(\nabla U+\nabla\psi)-C_Q^{**}(\nabla U)\bigr)\,dy\leq 2\gamma|O|+\int_{R_h}\bigl(C_Q(\nabla U)-C_Q^{**}(\nabla U)\bigr)\,dy.
\]
For fixed $\gamma$, we have $|R_h|\to0$ and $\|\psi\|_\infty\leq h\max_j\|\varphi_j\|_\infty\to0$ as $h\to0$. Since $\eta\leq U\leq1-\eta$ on $O$, we obtain $0\leq U+\psi\leq1$ for small $h$, and
\[
    \left|\int_O\omega_p\bigl(W(U+\psi)-W(U)\bigr)\,dy\right|\leq \omega_p|O|\,\|W'\|_{L^\infty(0,1)}\|\psi\|_\infty.
\]
Choosing first $\gamma$ and then $h$ sufficiently small gives the claimed estimate. The rotated case follows from $(C_Q\circ O_\nu)^{**}=C_Q^{**}\circ O_\nu$.
\end{proof}

\subsection{Density for the limit energy}
\label{app:density-proof}

\begin{proof}[Proof of Proposition~\ref{prop:density}]
Fix $E$ and let $Q^{[r]}$ be the radial projection of $Q$ onto $\{|A|\leq r\}$. Write $Q^{[r]}=\theta Q$, with $0\leq\theta\leq1$. Since
\[
    M(Q^{[r]})=\theta M(Q)+(1-\theta)(s_+/d)I_d,
\]
convexity of $|\cdot|^2$ gives, for $0\leq\alpha\leq\max g$,
\[
    f_\alpha(Q^{[r]},p)\leq \omega_a b_d(Q,p)+\bigl(\alpha+\omega_a(s_+/d)^2\bigr)|p|\leq C f_{g(1/4)}(Q,p),
\]
with $C$ independent of $r$ and $Q$. Taking convex envelopes in $p$ and using \eqref{eq:falpha} and $g\geq g(1/4)$ on $[1/4,3/4]$, we obtain
\begin{equation}\label{eq:truncdensity}
    \tau(Q^{[r]},p)\leq C h_{g(1/4)}(Q,p)\leq 2C\tau(Q,p).
\end{equation}
The radial projection is $1$-Lipschitz and fixes $\{|Q|\leq r\}$. Hence
\[
    |Q^{[r]}-Q|\leq |Q|\mathbf1_{\{|Q|>r\}},\qquad|\nabla Q^{[r]}-\nabla Q|\leq 2|\nabla Q|\mathbf1_{\{|Q|\geq r\}},
\]
so $Q^{[r]}\to Q$ in $H^1$. On $\partial^*E$, the precise representative of $Q^{[r]}$ is the radial projection of $\widetilde Q$. Thus \eqref{eq:truncdensity} and dominated convergence give
\[
    \int_{\partial^*E}\tau(\widetilde{Q^{[r]}},\nu_E)\, d\mathcal H^{d-1}\to\int_{\partial^*E}\tau(\widetilde Q,\nu_E)\,d\mathcal H^{d-1}.
\]

For bounded $Q$, the periodic mollifications $Q_h=\rho_h*Q$ satisfy $Q_h\to Q$ in $H^1$ and $\|Q_h\|_\infty\leq\|Q\|_\infty$. At $\mathcal H^{d-1}$-a.e.\ $x\in\partial^*E$,
\[
    |Q_h(x)-\widetilde Q(x)|\leq \frac{C}{|B_h(x)|}\int_{B_h(x)}|Q(y)-\widetilde Q(x)|\,dy\to0.
\]
The surface energy therefore converges by \eqref{eq:taubounds}. In both approximation steps, the bulk energy in \eqref{eq:bulk} converges by strong $H^1$ convergence, the embedding $H^1\hookrightarrow L^4$, and the quartic growth of $V_d$.

Now fix a smooth periodic tensor $Q_0$. Periodic mollification of $\chi_E$ \cite[Chapter~3]{AFP}, followed by piecewise affine interpolation on sufficiently fine periodic triangulations, gives $0\leq w_m\leq1$ such that
\[
    w_m\to\chi_E \quad\text{in }L^1(\Omega),\qquad\int_\Omega|\nabla w_m|\,dx\to\Per(E).
\]
Choose $\eta_m\downarrow0$ with $\|w_m-\chi_E\|_{L^1}=o(\eta_m)$. By coarea, there exists $t_m\in(\eta_m,1-\eta_m)$ distinct from the vertex values such that $P_m^0=\{w_m>t_m\}$ is polyhedral and
\[
    |P_m^0\triangle E|\leq \eta_m^{-1}\|w_m-\chi_E\|_{L^1},\qquad\Per(P_m^0)\leq \frac{1}{1-2\eta_m}\int_\Omega|\nabla w_m|\,dx+\frac1m.
\]
Thus $|P_m^0\triangle E|\to0$ and, by lower semicontinuity, $\Per(P_m^0)\to\Per(E)$.

To impose $|P_m|=v$, suppose first that $|P_m^0|<v$. Let $K_\ell$ be the cube of side length $\ell$ centered at a density point of $\Omega\setminus E$. For each sufficiently small fixed $\ell>0$,
\[
    |K_\ell\setminus P_m^0|\to |K_\ell\setminus E|>0,\qquad v-|P_m^0|\to0.
\]
Since $\ell\mapsto |K_\ell\setminus P_m^0|$ is continuous and nondecreasing, the smallest $\ell_m$ satisfying $|K_{\ell_m}\setminus P_m^0|=v-|P_m^0|$ tends to zero. Set $P_m=P_m^0\cup K_{\ell_m}$. If $|P_m^0|>v$, remove a cube in the same way at a density point of $E$; if $|P_m^0|=v$, take $P_m=P_m^0$ and $\ell_m=0$. The resulting sets are polyhedral, have volume $v$, and satisfy
\[
    |P_m\triangle P_m^0|=\bigl||P_m^0|-v\bigr|,\qquad\Per(P_m)\leq\Per(P_m^0)+2d\,\ell_m^{d-1}.
\]
Since $d\geq2$, lower semicontinuity gives
\[
    \chi_{P_m}\to\chi_E\quad\text{in }L^1(\Omega),\qquad\Per(P_m)\to\Per(E).
\]

By this strict $BV$ convergence and Reshetnyak's continuity theorem \cite[Proposition~2.3(ii)]{Bouchitte},
\[
    \int_{\partial^*P_m}\tau(Q_0,\nu_{P_m})\,d\mathcal H^{d-1}\to\int_{\partial^*E}\tau(Q_0,\nu_E)\,d\mathcal H^{d-1},
\]
since $(x,p)\mapsto\tau(Q_0(x),p)$ is continuous and positively one-homogeneous in $p$. The bulk terms in \eqref{eq:bulk} converge by $|P_m\triangle E|\to0$ and smoothness of $Q_0$. A diagonal choice gives the sequence asserted in Proposition~\ref{prop:density}.
\end{proof}

\bibliographystyle{elsarticle-num}
\bibliography{main}
\end{document}